\documentclass[a4paper,10pt]{amsart}
\usepackage{amsmath,amsthm,amssymb,latexsym,enumerate,xcolor,hyperref}
\usepackage{graphicx}
\usepackage{esint}
\usepackage{comment}
\usepackage{eucal}

\usepackage{caption}
\usepackage{tikz}
\usetikzlibrary{arrows.meta}

\numberwithin{equation}{section}

\makeatletter
\@namedef{subjclassname@2020}{\textup{2020} Mathematics Subject Classification}
\makeatother

\begin{document}

\newtheorem{thm}{Theorem}[section]
\newtheorem{prop}[thm]{Proposition}
\newtheorem{lem}[thm]{Lemma}
\newtheorem{cor}[thm]{Corollary}
\newtheorem{rem}[thm]{Remark}
\newtheorem{ex}[thm]{Example}
\newtheorem*{defn}{Definition}

\newcommand{\DD}{\mathbb{D}}
\newcommand{\NN}{\mathbb{N}}
\newcommand{\ZZ}{\mathbb{Z}}
\newcommand{\QQ}{\mathbb{Q}}
\newcommand{\RR}{\mathbb{R}}
\newcommand{\CC}{\mathbb{C}}
\renewcommand{\SS}{\mathbb{S}}

\renewcommand{\theequation}{\arabic{section}.\arabic{equation}}

\newcommand\ddfrac[2]{\frac{\displaystyle #1}{\displaystyle #2}}

\newcommand{\supp}{\mathop{\mathrm{supp}}}    

\newcommand{\cb}{\color{blue}}   
\newcommand{\cre}{\color{red}}   
\newcommand{\re}{\mathop{\mathrm{Re}}}   
\newcommand{\im}{\mathop{\mathrm{Im}}}   
\newcommand{\dist}{\mathop{\mathrm{dist}}}  
\newcommand{\link}{\mathop{\circ\kern-.35em -}}
\newcommand{\spn}{\mathop{\mathrm{span}}}   
\newcommand{\ind}{\mathop{\mathrm{ind}}}   
\newcommand{\rank}{\mathop{\mathrm{rank}}}   
\newcommand{\Fix}{\mathop{\mathrm{Fix}}}   
\newcommand{\codim}{\mathop{\mathrm{codim}}}   
\newcommand{\conv}{\mathop{\mathrm{conv}}}   
\newcommand{\osc}{\mathop{\mathrm{osc}}}  
\newcommand{\epsi}{\mbox{$\varepsilon$}}
\newcommand{\eps}{\mathchoice{\epsi}{\epsi}
{\mbox{\scriptsize\epsi}}{\mbox{\tiny\epsi}}}
\newcommand{\cl}{\overline}
\newcommand{\pa}{\partial}
\newcommand{\ve}{\varepsilon}
\newcommand{\zi}{\zeta}
\newcommand{\Si}{\Sigma}

\newcommand{\cC}{\mathcal{C}}
\newcommand{\cD}{{\mathcal D}}
\newcommand{\cE}{{\mathcal E}}
\newcommand{\cF}{{\mathcal F}}
\newcommand{\cG}{{\mathcal G}}
\newcommand{\cH}{{\mathcal H}}
\newcommand{\cI}{{\mathcal I}}
\newcommand{\cJ}{{\mathcal J}}
\newcommand{\cK}{{\mathcal K}}
\newcommand{\cL}{{\mathcal L}}
\newcommand{\cM}{\mathcal{M}}
\newcommand{\cN}{{\mathcal N}}
\newcommand{\cP}{\mathcal{P}}
\newcommand{\cR}{{\mathcal R}}
\newcommand{\cS}{{\mathcal S}}
\newcommand{\cT}{{\mathcal T}}
\newcommand{\cU}{{\mathcal U}}
\newcommand{\cV}{\mathcal{V}}
\newcommand{\cX}{\mathcal{X}}

\newcommand{\cOS}{\overset{o}{\cS}}

\newcommand{\ol}{\overline}
\newcommand{\ul}{\underline}
\newcommand{\vp}{\varphi}
\newcommand{\es}{\mathop{\mathrm{esssup}}}   

\newcommand{\al}{\alpha}
\newcommand{\be}{\beta}
\newcommand{\la}{\lambda}
\newcommand{\La}{\Lambda}    
\newcommand{\de}{\delta}    
\newcommand{\fhi}{\varphi} 
\newcommand{\ga}{\gamma}    
\newcommand{\ka}{\kappa}   
\newcommand{\Te}{\Theta}   
\newcommand{\Om}{\Omega}
\newcommand{\na}{\nabla}

\newcommand{\core}{\heartsuit}
\newcommand{\diam}{\mathrm{diam}}
\newcommand{\loc} {\mathrm{loc}}
\newcommand{\reg} {\mathrm{reg}}
\newcommand{\sing} {\mathrm{sing}}

\newcommand{\lan}{\langle}
\newcommand{\ran}{\rangle}
\newcommand{\tr}{\mathop{\mathrm{tr}}}
\newcommand{\diag}{\mathop{\mathrm{diag}}}
\newcommand{\dv}{\mathop{\mathrm{div}}}
\newcommand{\one}{\mathcal{X}}

\newcommand{\nr}{\Vert}
\newcommand{\De}{\Delta}
\newcommand{\om}{\omega}
\newcommand{\si}{\sigma}
\newcommand{\te}{\theta}
\newcommand{\Ga}{\Gamma}

\title[Time-invariant surfaces for sign-changing caloric functions]{Time-invariant surfaces \\ for sign-changing caloric functions}

\author[D. Berti]{Diego Berti}
\address{Dipartimento di Matematica ``G. Peano'',
Universit\` a di Torino, Torino (Italy).}
    \email{diego.berti@unito.it}

\author[R. Magnanini]{Rolando Magnanini}
\address{Dipartimento di Matematica ed Informatica ``U.~Dini'',
Universit\` a di Firenze, Firenze (Italy).}
    \email{rolando.magnanini@unifi.it}
    \urladdr{https://people.dimai.unifi.it/magnanini/}

\author[M. Marini]{Michele Marini}
\address{Dipartimento di Ingegneria (DING), Universit\`a del Sannio, Benevento (Italy).}
    \email{mmarini@unisannio.it}


\begin{abstract}
{
We consider a Cauchy-Dirichlet problem for the  heat equation in a bounded $C^{1,1}$ domain, with homogeneous initial values and continuous Dirichlet boundary values. In this setting, we investigate the geometric properties of time-invariant level surfaces of the solution.
\par
Surprisingly, unlike in the non-negative regime, where the presence of an invariant surface forces spherical symmetry, sign-changing boundary data break radial rigidity and lead to mirror symmetry, instead. 
\par
First, by using our previously established generalization of Varadhan's asymptotic formula for short-times, we rule out the occurrence of  invariant surfaces compactly contained in the domain.
Thus, in the sign-changing setting,
any invariant surface must reach the boundary of the domain. This, in particular, forces the relevant level function to be identically zero in time. 
\par
Secondly, we show that, in arbitrary dimension, the presence of a locally flat portion in an invariant surface entails global mirror symmetry of the domain and odd symmetry of the boundary data and solution across the corresponding hyperplane. In dimension two, we remove the flatness requirement, when the non-zero set of the boundary data is dense in the boundary. In fact, we show that any invariant curve with endpoints on the boundary contains a straight normal segment. This fact yields global reflection symmetry and, for simply connected domains, a complete  classification.
}
\end{abstract}



\maketitle



\section{Introduction}
Let $\Om$ be a bounded domain in the Euclidean space $\RR^N$, $N\ge 2$, and consider a solution $u=u(x,t)$ of the heat equation:
\begin{equation}
\label{heat}
u_t=\De u \ \mbox{ in } \ \Om\times(0,\infty).
\end{equation}
A \textit{time-invariant} or \textit{stationary} surface for $u$ is 
a level surface $\Ga\subset\Om$ of $u$ such that
\begin{equation}
\label{stationary}
u(x,t)=c(t) \ \mbox{ for } \ (x,t)\in \Ga\times (a,b),
\end{equation}
for some function $c:(a,b)\to\RR$ of the time $t$.
\par
Starting from \cite{Kl} and \cite{Za}, time-invariant surfaces for solutions of the heat equation have been investigated in a number of papers.  We will recall in the sequel only those useful to our discussion and refer the interest reader to \cite{BMM}, for a more detailed bibliography.
\par
It is known that the requirement \eqref{stationary} introduces some kind of rigidity on $u$. 
For instance, it is possible to characterize solutions which have all their level surfaces invariant, as in \cite{MM2}. There, the relevant rigidity results are also extended to solutions of a variety of equations, linear and nonlinear. 
\par
Adding  initial and boundary conditions to \eqref{heat} gives extra rigidity.
One quite general setting is given by adding to \eqref{heat} the conditions:
\begin{equation}
\label{cauchy-dirichlet-cond}
u=0  \ \mbox{ on } \ \Om\times\{ 0\}, \quad
 u=f \ \mbox{ on } \ \pa\Om\times(0,\infty).
\end{equation}
Here, we can assume that $f$ is continuous on the boundary $\pa\Om$.
A virtually conclusive result was obtained in \cite{MS1}, when $f$ is a non-zero constant, say  $f\equiv 1$. Under this assumption, it turns out that, if $\Ga=\pa D$, with $\ol{D}\subset\Om$, $u$ is the solution of \eqref{heat}, \eqref{cauchy-dirichlet-cond}, and $u$ satisfies \eqref{stationary}, then $D$ and $\Om$ must be concentric balls. The result holds under suitable regularity assumptions on $\pa\Om$ and $\pa D$ (see \cite{MS1, MS6}). The technique employed in \cite{MS1} has also been successful in treating time-invariant surfaces in nonlinear frameworks (\cite{MS2}, \cite{BM1}-\cite{BM3}).
\par
Recently, the more general case in which $f$ is allowed to be non-constant has been addressed in \cite{BMM}. In this case, when $\Ga$ is invariant for all times (i.e. when $a=0$, $b=\infty$), the relevant conclusion does not change. In fact, by analysing the behavior of $u$ for large times, it can be shown that $f$ must be constant, and hence the spherical symmetry of $D$ and $\Om$ ensues from the \cite{MS1} result (see \cite[Theorem 1.4]{BMM}). 
\par
The situation changes when we assume that $a=0$ and $b$ is finite, that is when we are only allowed to analyse the short-time behavior of $u$. The assumed variability of $f$ introduces some extra degrees of freedom and the mentioned assumption, i.e. $\Ga=\pa D$, is no longer sufficient to obtain spherical rigidity. However, when $f\ge 0$, a radial symmetry result can still be obtained  if the distance functions $d_{\pa\Om}$ and $d_\cS$ of points in $\Om$ to $\pa\Om$ and the (open) support $\cS=\{x\in\pa\Om: f(x)>0\}$ of $f$ coincide. (We refer the reader to Section \ref{sec:preliminaries} for the exact definition of the distance.) In fact, if we assume that $u$ admits \textit{two} disjoint invariant surfaces $\Ga_1=\pa D_1$ and $\Ga_2=\pa D_2$ contained in $\Om$, then we can infer that $D_1$, $D_2$, and $\Om$ must be concentric balls (\cite[Theorem 1.5]{BMM}).
\par
The aim of this paper is to analyse the case in which $f$ is allowed to change sign. The problem is intriguing, as \cite[Remark 3.9]{BMM} shows. In fact, if $\Om$ is a ball and $f$ is \textit{oddly symmetric} with respect to a hyperplane passing through the center of $\Om$, it is not difficult to see that the same hyperplane is a time-invariant surface at level zero. Furthermore, we can imagine more complicated situations, in which the function
$f$ is also (oddly) symmetric with respect to other hyperplanes passing through the
center. We thus obtain that the relevant pencil of hyperplanes is time-invariant. In particular, differently from the case $f\ge 0$, when $f$ changes sign, time-invariant ``surfaces'' may \textit{extend up to the boundary} and \textit{have self-intersections!} In other words, this example suggests that the topological and geometric scenario for possible time-invariant surfaces may be completely different. The main (somewhat surprising) novelty of this paper is the confirmation that, in the sign-changing regime, spherically symmetric invariant surfaces are not possible and irregular invariant surfaces may occur.
\par
To begin with, already in \cite[Theorem 1.6]{BMM}, it is shown that, when $f$ is sign-changing, time-invariant surfaces which are compactly contained in $\Om$ are not possible. This non-existence result relies on the properties of what we called the \textit{set of degeneracy}, defined by 
$$
G=\{x\in\ol{\Om}: d_{\cS^+}(x)=d_{\cS^-}(x)\}, 
$$ 
where
$$
\cS^\pm=\{x\in\pa\Om: \pm f(x)>0\}.
$$
Occasionally, we will denote $\cS=\cS^+\cup\cS^-$ and, when $f\ge 0$,  mean that $\cS=\cS^+$.
\par
The assumptions on $G$ used in \cite[Theorem 1.6]{BMM} were quite technical.
Thus, in the next theorem, we remove them and obtain a non-existence result under the mere assumption that the interior of $G$ is empty. Note that it may happen that $G$ contains interior points, as shown in \cite[Example 2.4]{BMM}.

\begin{thm}[No interior invariant surface when $\pa G=G$]
\label{thm:no-interior}
Let $\Om\subset\RR^N$, with $N\ge 2$, 
be a bounded domain with boundary $\pa\Om$ of class $C^{1,1}$ and assume that $f\in C(\pa\Om)$ changes sign.
Set $0=a<b<\infty$ and let $u=u(x,t)$ be the solution of \eqref{heat}, \eqref{cauchy-dirichlet-cond}. 
\par
Suppose
that $G$ has no interior points. 
Then, \eqref{stationary} cannot be satisfied
 for a surface of the type $\Ga= \pa D$, where $D$ is a domain with $\ol{D}\subset\Om$, satisfying the interior sphere property.
\end{thm}
Sufficient geometric conditions on $\Om$ and $f$ ensuring that $G$ has empty interior are provided in Proposition~\ref{prop:empty-interior-G}.
\par
Theorem \ref{thm:no-interior} suggests that, for sign-changing boundary data, in order to obtain possible rigidity results for invariant surfaces, we must allow $\Ga$ to reach the boundary.
Also, notice that, as shown in Lemma \ref{lem: c=0},  the only possibility is that \eqref{stationary} must hold with $c(t)\equiv0$. 
\par
We then present two new rigidity 
results.
The first applies to arbitrary dimension,  when a portion of the invariant surface is
contained in an $(N-1)$-dimensional hyperplane $H$ (or line $\ell$ when $N=2$). In what follows, $\cR:\RR^N\to\RR^N$ denotes the mirror reflection with respect to $H$ (or $\ell$).

\begin{thm}[Mirror symmetry for a locally flat invariant surface]
\label{thm:locally flat}
Let $\Om\subset\RR^N$, $N\ge 2$, be  a bounded domain  with boundary of class $C^{1,1}$ and containing the origin. 
\par
Let $f$  be a continuous sign-changing function on $\pa\Om$ and assume that  the set 
$\cS=\{ x\in\pa\Om : f(x)\ne 0\}$ 
is dense in $\pa\Om$.
Let $u=u(x,t)$ be the solution of \eqref{heat}, \eqref{cauchy-dirichlet-cond}. 
\par
Suppose that there are a hyperplane $H$ containing $0$ and a radius $\de>0$ such that \eqref{stationary} holds with 
$\Ga=H \cap B_\de(0)$, $c \equiv 0$, and $a=0$.
Then, $\Om= \cR(\Om)$, $f(x) = -f(\cR x)$, for every $x\in\pa\Om$, and $u(x, t) = -u(\cR x, t)$,
for every $x\in\Om$ and $t \in (0,\infty)$.
\end{thm}

In dimension two, the next result shows that the local flatness of the invariant curve needs not be assumed a
priori. Also, note that no global topological assumption is required (e.g., that $\Ga$ disconnects $\Om$ or that $\Ga$ is a simple curve). To the best of our knowledge, this is the first result of this kind concerning invariant surfaces.

\begin{thm}[Plane mirror symmetry] 
\label{thm:plane-symmetry}
Let $\Om\subset\RR^2$ be a bounded domain with boundary of class $C^{1,1}$. Let $f$  be a continuous sign-changing function on $\pa\Om$ and assume that $\cS=\{ x\in\pa\Om : f(x)\ne 0\}$ is dense in $\pa\Om$.
 Let $u=u(x,t)$ be the solution of \eqref{heat}-\eqref{cauchy-dirichlet-cond}.
\par
Assume that $\Ga$ is a curve with endpoints in $\pa\Om$ and \eqref{stationary} holds with $a=0$ on $\Gamma \cap \Om$. Then, it holds that
\begin{enumerate}[(i)]
\item there exists a line $\ell$ such that $\Ga\cap\ell$ is a segment;
\item $u(x, t) = 0$ for every $x\in \Om\cap\ell$ and $t\in(0,\infty)$;
\item $\Om=\cR(\Om)$ (hence $\ell$ meets $\pa\Om$ orthogonally); 
\item $f(x) = -f(\cR x)$, for every $x\in\pa\Om$, and $u(x, t) = -u(\cR x, t)$, for every
$x\in\Om$ and $t\in(0,\infty)$;
\item if $\Om$ is simply connected, then $\Om\cap\ell$ is connected.
\end{enumerate}
\end{thm}
\par
It is worth observing that Theorem \ref{thm:plane-symmetry} does not rule out the possibility that $\Om, f$, and $u$ may enjoy the above symmetry with respect to more than one line. Accordingly, $\Ga$ may contain a pencil of segments through a common point. We will present a more detailed analysis of this phenomenon in Corollaries \ref{cor: Om periodic 1} and \ref{cor: Om periodic 2}.
 Those results show that the situation described in \cite[Remark 3.9]{BMM} is the only possible, at least in the plane and when $\Om$ is simply connected.
\par
To conclude this introduction, we spend a few words on the ideas underlying the proofs of our results. Some of them are based on some definitions and asymptotic formulas proved in \cite{BMM}. We collect those pertinent to our discussion in Section \ref{sec:preliminaries}.
\par
The proof of Theorem \ref{thm:no-interior} hinges on two geometric lemmas that exploit the asymptotic behavior provided by a Varadhan-type formula 
for degenerate boundary data, proved in \cite{BMM} and presented in Section \ref{sec:preliminaries}. This analysis allows to conclude that the distance of points in $\Om$ to $\pa\Om$ is constant on $\Ga$. Coupling this information with the regularity assumed on $\Ga$ gives that one of the sets $\cS^{+}$ or $\cS^{-}$ must be empty.
The details can be found in Section \ref{sec:no-existence}. In that section, we also give an upgrade of \cite[Theorem 1.5]{BMM}.
\par
In Section \ref{sec:touches-the-boundary}, we prove Theorems \ref{thm:locally flat} and \ref{thm:plane-symmetry}. The proof of Theorem \ref{thm:locally flat} relies on two ingredients. These are the analyticity of $u(x,t)$ in $x$ and the boundary layer for $t\to 0^+$, arising from the initial and boundary conditions. 
For the proof of Theorem \ref{thm:plane-symmetry}, we use the fact that, since $c(t)\equiv0$, the invariant surface must be contained in the degeneracy set $G$. The geometric structure of $G$ then forces the invariant surface to be locally flat, at least near the boundary of $\Om$. Hence, Theorem \ref{thm:locally flat} applies.
\par
Finally, we also draw the reader's attention at Corollaries \ref{cor: Om periodic 1} and \ref{cor: Om periodic 2}. In the former,  we analyze the dihedral symmetry structure arising when the invariant curve meets the boundary along two distinct lines. In the latter, we derive a complete geometric classification of time-invariant curves in simply connected planar domains.

\section{Preliminaries}

\label{sec:preliminaries}

\subsection{Geodesics and intrinsic distance.}
Let $\Om$ be a bounded domain in the Euclidean space $\RR^N$, $N\ge 2$. In these notes, we shall always assume that the boundary $\pa\Om$ of $\Om$ is of class $C^{1,1}$.
\par
For any pair of points $x, y \in \ol{\Om}$, we denote by $d(x,y)$ the \textit{intrinsic (geodesic) distance} in $\overline{\Om}$, defined as
\[
d(x,y) = \inf \left\{ \int_0^1 |\ga'(t)|\,dt
:\, \ga:[0,1]\to\ol{\Om} \text{ rectifiable, } \ga(0)=x,\, \ga(1)=y \right\}.
\]
Accordingly, for any non-empty subset $E \subset \overline{\Om}$, the intrinsic distance from a point $x \in \overline{\Om}$ to $E$ is given by
\[
d_E(x) = \inf_{y \in E} d(x,y).
\]
Notice that when $E = \pa\Om$, the intrinsic distance coincides with the Euclidean distance to the boundary, namely $d_{\pa\Om}(x) = \inf_{y\in\pa\Om}|x-y|$, since any Euclidean shortest segment from $x \in \Om$ to $\pa\Om$ lies entirely in $\overline{\Om}$.
Observe that, although the definition of $d$ given here is slightly different from that in \cite{BMM}, the two distances coincide.

\par
By the assumed compactness and regularity, for every $x, y \in \ol{\Om}$ there exists at least one minimizing geodesic $\ga : [0, d(x,y)] \to \overline{\Om}$, parametrized by arc-length,  connecting $x$ to $y$. Moreover, by a well-known regularity result, every minimizing geodesic in $\ol{\Om}$ is of class $C^1$ and any sub-arc of $\ga$ contained in the open set $\Om$ is a straight line segment (see \cite{AA}). The $C^{1,1}$-regularity also guarantees that $\pa\Om$
satisfies both the interior and exterior sphere conditions at every point and has positive reach (see \cite{Fe}).
In particular, there exists $\de> 0$ such that each point $x$ in the tubular neighborhood
\[
\Om_\de = \{x \in \Om : d_{\pa\Om}(x) < \de\}
\]
admits a unique nearest point $\Pi(x) \in \pa\Om$ satisfying $d_{\pa\Om}(x) = |x - \Pi(x)|$. The projection map $\Pi : \Om_\delta \to \pa\Om$ is continuous, and $d_{\pa\Om}$ is of class $C^{1,1}$ in $\Om_\delta$ with $\nabla d_{\pa\Om}(x) = -\nu_{\pa\Om}(\Pi(x))$, where $\nu_{\pa\Om}(y)$ denotes the outer unit normal to $\pa\Om$ at $y \in \pa\Om$.

\subsection{Varadhan's formula and short-time asymptotics.}
A key tool in our analysis is the generalization, established in \cite{BMM}, of Varadhan's classical asymptotic formula \cite{Va} for the short-time behavior of solutions of \eqref{heat}, \eqref{cauchy-dirichlet-cond}. When $f \equiv 1$, Varadhan's formula states that
\begin{equation}\label{e:varadhan}
\lim_{t \to 0^+} -4t\log u(x,t) = d_{\pa\Om}(x)^2 \quad \text{for every } x \in \overline{\Om}.
\end{equation}
In \cite[Theorem~1.1 and Corollary~1.2]{BMM}, formula \eqref{e:varadhan} is extended to  general continuous boundary data $f \in C(\pa\Om)$.
There, under our assumptions on $\Om$, it is shown that
\begin{equation}
\label{e:varadhan_BMM}
\lim_{t \to 0^+} -4t\log |u(x,t)| = d_{\cS}(x)^2 \quad \text{for every } x \in (\cS \cup \Om) \setminus G,
\end{equation}
and that the convergence is uniform on compact subsets of $(\cS \cup \Om) \setminus G$.
In particular, when $f \ge 0$ and $\cS^+ 
\ne \varnothing$, we have that $\cS^- = \varnothing$ and $G = \varnothing$, while $u > 0$ in $\Om \times (0,\infty)$. 

From \eqref{e:varadhan_BMM}, we immediately deduce the following two lemmas.

\begin{lem}
\label{l:pre}
Let $f\ge 0$. If $\Ga \subset \Om\cup \cS$ satisfies \eqref{stationary} with $a=0$, then $d_{\cS}$ is constant on $\ol{\Ga}$. 
\end{lem} 

\begin{proof}
Since $u$ is positive, then $G$ is empty and  \eqref{e:varadhan_BMM} reads as
\[
\lim_{t\to 0^+} -4t\log u(x,t) = d_{\cS}(x)^2,
\]
uniformly on compact subsets of $\Om\cup\cS$. Hence, we immediately obtain that 
$$
d_\cS(x)=\lim_{t\to 0^+} \left[-4t\log c(t)\right]^{1/2},
$$
for every $x\in\ol{\Ga}$.

\end{proof}


In the second lemma, we assume that $f$ changes sign (i.e., both $\cS^+$ and  $\cS^-$ are not empty) and define the open subsets of $\Om$:
\[
\Om^\pm = \{x \in \Om : \pm (d_{\cS^+}(x) - d_{\cS^-}(x)) < 0\}.
\]
Clearly, $d_{\cS} = d_{\cS^\pm}$ on $\cS^\pm \cup \Om^\pm$, so \eqref{e:varadhan_BMM} yields
\[
\lim_{t \to 0^+} -4t\log |u(x,t)| = d_{\cS^\pm}(x)^2 \quad \text{for every } x \in \cS^\pm \cup \Om^\pm.
\]

\begin{lem}\label{lem:pre}
For every $x \in \Om^\pm$, there exists $\bar t = \bar t(x) > 0$ such that $\pm u(x,t) > 0$ for every $t \in (0, \bar t]$.
\end{lem}
\begin{proof}
We prove the statement for $x \in \Om^+$, the case $x \in \Om^-$ being analogous. Set $f^+ = \max\{f,0\}$ and $f^- = \max\{-f,0\}$, and denote by $u^+$ and $u^-$ the solutions of \eqref{heat}, \eqref{cauchy-dirichlet-cond} with boundary data $f^+$ and $f^-$, respectively. By linearity, $u = u^+ - u^-$ in $\Om \times (0,\infty)$ and, by the strong maximum principle, we know that  $u^+, u^- > 0$ in $\Om \times (0,\infty)$, since $\cS^\pm \ne \varnothing$. Applying \eqref{e:varadhan_BMM} to $u^+$ and $u^-$, we obtain that
\[
\lim_{t \to 0^+} 4t\log\left(\frac{u^+(x,t)}{u^-(x,t)}\right) = d_{\cS^-}(x)^2 - d_{\cS^+}(x)^2 > 0,
\]
because $x \in \Om^+$. In particular,
\[
\liminf_{t \to 0^+} \frac{u^+(x,t)}{u^-(x,t)} > 1.
\]
This gives that $u(x,t) = u^+(x,t) - u^-(x,t) > 0$ for all sufficiently small $t > 0$.
\end{proof}

\section{Non existence of invariant surfaces when $\ol{D}\subset\Om$}
\label{sec:no-existence}


We begin with an auxiliary lemma. It improves an earlier version contained in \cite[Lemma 4.9]{BMM}, as for item (iii). For completeness, we reproduce here all the steps of the proof.

\begin{lem}[The location of $\Ga$]
\label{lem:location-invariant-surface}
Let $\Om\subset\RR^N$, $N\ge 2$, be a bounded domain with boundary $\pa\Om$ of class $C^{1,1}$. Let $f\in C(\pa\Om)$, suppose that it changes sign, 
and assume that $G$ has no interior points. 
Let $u=u(x,t)$ be the solution of \eqref{heat}, \eqref{cauchy-dirichlet-cond}.
\par
If $\Ga=\pa D$, with $\ol{D}\subset\Om$, and \eqref{stationary} holds with $a=0$, then 
\begin{enumerate}[(i)]
\item  $\Ga\not\subseteq G$;
\item either $D\subset \ol{\Om^+}$ or $D\subset \ol{\Om^-}$;
\item  there exists $R>0$ such that either $d_{\cS^+}=R$ or $d_{\cS^-}=R$ on $\Ga$.
\end{enumerate}
\end{lem}

\begin{proof} 
(i) It is clear that $D$ is not contained in $G$, since $G$ has empty interior.
Without loss of generality, we can then assume that $D\cap\Om^+$ contains a point $x$, namely, $d_{\cS^+}(x)<d_{\cS^-}(x)$. Next, let $y\in\ol{\cS^+}$ be such that {$d(x,y)=d_{\cS^+}(x)$}.
Since $\ol{D}\subset\Om$, on the { geodesic} joining $x$ to $y$, there is a point $x'$ belonging to $\Ga$. It is easy to check that 
\begin{equation}\label{e: x'inOm+}
d_{\cS^+}(x')=d_{\cS^+}(x)-{d(x,x')}<d_{\cS^-}(x)-{d(x,x')}\le d_{\cS^-}(x').
\end{equation}
The last inequality follows from the triangle inequality. We thus infer, in particular, that $x'\in\Ga\setminus G$, and hence $\Ga\not\subseteq G$ holds true.
\par
(ii) Next, by the same arguments, we have that $D\cap\Om^\pm\ne\varnothing$ if and only if $\Ga\cap\Om^\pm\ne\varnothing$. Now, by Lemma \ref{lem:pre}, we have that $u(x, t) > 0$ for $x\in\Om^+$ and $u(x, t) < 0$ for $x\in\Om^-$, if $t$ is sufficiently small.
Thus, $\Ga=\pa D$ cannot
intersect both $\Om^+$ and $\Om^-$. Item (ii) then follows at once.
\par
(iii) Thanks to item (ii), we may assume that $D \subset \ol{\Om^+}$. Since $\Ga\subset \ol{\Om^+} \cap \Om$, we then have $\Ga \setminus G \subset \Om^+$. Moreover, $\Ga \setminus G \neq \varnothing$ by item (i). Next, by Lemma \ref{lem:pre}, $c(t) = u(x,t) > 0$ for any $x \in \Ga \setminus G$ and any sufficiently small $t > 0$. Applying \eqref{e:varadhan_BMM} then yields:
\[
d_{\cS^+}(x) = \lim_{t \to 0^+} [-4t \log c(t)]^{1/2}\quad \text{for every } x \in \Ga \setminus G.
\]
If we denote the right-hand side by $R$, then $R > 0$, since $\ol{D} \subset \Om$. By combining $d_{\cS^+} = R$ on $\Ga \setminus G$ with the first equality in \eqref{e: x'inOm+},
we get that $d_{\cS^+}(x)\ge R$, for every $x\in D\setminus G$, and hence, by continuity, also for every $x\in\overline D$. In particular, $d_{\cS^+}\ge R$ on $\Ga$.
\par
Next, in order to complete the proof, we must show that $d_{\mathcal{S^+}}\le R$.
Let $u^+$ be the solution of \eqref{heat}, \eqref{cauchy-dirichlet-cond} with $f$ replaced by $f^+=\max{\{f,0\}}$. By comparison, we have: $u^+ \ge u$ in $\Om \times(0,\infty)$. Thus, for every $x\in\Ga$, we compute:
$$d_{\cS^+}^2(x)=\lim_{t\to 0^+}-4t\log u^+(x,t)\le \lim_{t \to 0^+}-4t\log c(t)=R^2.$$
Here we used \eqref{e:varadhan_BMM} for $u^+$.
\end{proof}

In \cite{BMM}, the equality $d_{\cS^+}= R$ was proved only for $x\in\Ga\setminus G$. As we shall see in the following geometric lemma, extending this relation to the whole of $\Gamma$ ensures that the closest points to $\Gamma$ in $\pa\Om$ lie in the support of $f$.

\begin{lem}
\label{lem: constant distance from the boundary}
    Let $\Om$ be a bounded domain, with $\pa\Om$ of class $C^{1,1}$. Assume that $f\in C(\pa\Om)$ with  $\varnothing\not=\cS\subset\pa\Om$.
Let $D$, with $\ol{D}\subset\Om$, be a domain with differentiable boundary $\Ga$.
\par
If there exists a constant $R>0$ such that $d_{\cS}=R$ on $\Ga$, 
then $d_{\pa\Om}=R$ on $\Ga$.
\end{lem}

\begin{proof}
 Let $z \in \Ga$ be a minimizing point for $d_{\pa\Om}$ on $\Ga$ and set $r=d_{\pa\Om}(z)$. We will show that $r=R$. 
\par
Take $z'\in\pa\Om$ such that $r=|z-z'|$.
Note that $z\in\ol{B_r(z')}\cap \pa D$ and $B_r(z')\cap D = \varnothing$. Since $\Ga$ is differentiable, the outer unit normal $\nu_{\Ga}(z)$ to $\Ga$ at $z$ equals $(z'-z)/r$.
\par
Next, let $\ga:[0,R]\to \ol{\Om}$ be the curve of minimal length (parametrized by arc-length)  among all curves connecting $z$ and $\ol\cS$. Set 
$$
s^* =\sup \{s\in [0,R]\,:\, \gamma(\tau)\in\Om \ \mbox{ for every } \ \tau \in [0,s)\}.
$$ 
Note that $\ga([0,s^*])$ is a line segment.
\par
For every $y\in\Ga$, we have that
    \[
    R=d_\cS(y) \le d(y,\gamma(R))\le d(y,\gamma(s^*))+(R-s^*).
    \]
Then, in particular, $s^*=d(z,\ga(s^*))\le d(y,\ga(s^*))$, and thus $\nu_\Ga(z)$ is parallel to $-\ga'(0)$. Since $\ga([0,s^*])$ is a line segment, we have:
    \[
    \nu_\Ga(z)=\frac{\ga(s^*)-z}{s^*},
    \]
and hence 
\[
\frac{\ga(s^*)-z}{s^*}=\frac{z'-z}{r}.
\]
We are going to show that $z'=\ga(s^*)$. Clearly, 
\[
r=d_{\pa\Om}(z)\le|\ga(s^*)-z|=s^*.
\]
On the other hand, since $\ga([0,s^*])$ is a line segment, if $r<s^*$ we have $z'\in\ga((0,s^*))$, thus violating the definition of $s^*$. Thus $r=s^*$ and $z'=\ga(s^*)$.
\par
We are now in a position to prove that $r=R$. Since $z'$ minimizes the distance from $z$ to $\pa\Om$, we have that
\begin{equation}
\label{e: nuom}
\nu_{\partial\Om}(z')=\frac{z'-z}{r}.
\end{equation}
Assume now, by contradiction, that $s^*<R$. Since $\ga$ is of class $C^1$ (see for instance \cite{AA}) and $\ga([0,s^*])$ is a line segment, \eqref{e: nuom} yields that $\nu_{\pa\Om}(z')=\ga'(s^*)$.
Moreover, $s^*$ is a local minimum for the function $s\mapsto d_{\pa\Om}(\gamma(s))$. Since  $d_{\pa\Om}$ is differentiable at least in a neighborhood of $\pa\Om$, we can compute
\[
0= \frac{d}{ds}d_{\pa\Om}\circ\ga(s^*)=-\lan\nu_{\pa\Om}(\ga(s^*)),\gamma'(s^*)\ran=-|\nu_{\pa\Om}(z')|^2=-1.
\]
This is the desired contradiction.
Therefore, $r = R$ and hence $d_{\pa\Om} = R$ on $\Ga$.
\end{proof}

\begin{rem}
{\rm
 The assumption that $\pa D$  is differentiable can be replaced by  the interior sphere condition.
    Indeed, in the proof, we only needed the existence of normal vectors at points admitting an exterior touching ball. However, the interior sphere condition immediately gives that, at those points, $\Ga$ must also be differentiable.
}
\end{rem}

\begin{proof}[Proof of Theorem \ref{thm:no-interior}]
Item (iii) of Lemma~\ref{lem:location-invariant-surface} and Lemma~\ref{lem: constant distance from the boundary} give that $d_{\pa\Om}(x)= R$, for every $x\in\Ga$. 
Define $D_R=\{x\in\RR^N\,:\,|x-y|<R,\,\text{for some $y\in D$}\}$.
Note that, since $\ol{D}\subset\Om$ and $d_{\pa\Om}=R$ on $\Ga=\pa D$, we have $d_{\pa\Om}(y)\ge R$ for every $y\in D$, which ensures that $D_R\subset\Om$.
\par
{\it Step 1:} $\pa D_R\subset \pa\Om$. Let $x\in \pa D_R$ and $y\in\Ga$ and $z\in\pa\Om$ be such that $|x-y|=R$ and $|z-y|=R$. Arguing as in Lemma \ref{lem: constant distance from the boundary}, we get that
\[
\frac{x-y}{R}=\nu_{\Ga}(y)=\frac{z-y}{R},
\]
and hence $x=z\in\pa\Om$.
\par
{\it Step 2:} $D_R=\Om$. Clearly $D_R$ is open in the relative topology of $\Om$, as it is an open set in $\RR^N$. $D_R$ is also closed in $\Om$ since its relative closure equals $(D_R\cup\pa D_R)\cap \Om=D_R$. Since $\Om$ is connected, we conclude that $D_R=\Om$.
\par
{\it Step 3:} Conclusion. By virtue of item (ii) of Lemma \ref{lem:location-invariant-surface}, without loss of generality,  we can assume  that $\Ga\subset \ol{\Om^+}$. We claim that $\cS^-=\varnothing$.
Assume, by contradiction, that there exists $x\in\cS^-$. Since $\overline{D_R}=\overline{\Om}$ by Step 2, there exists $y\in\Gamma$ such that $|x-y|=R$. Lemma \ref{lem:location-invariant-surface} entails that $d_{\cS^+}(y)=R$. Then, there also exists $z\in\overline{\cS^+}$ such that $|z-y|=R$.
As in Step 1 we get that
\[
\frac{x-y}{R}=\nu_{\Gamma}(y)=\frac{z-y}{R},
\]
which gives $x=z$. This contradicts the fact that $\cS^-\cap\overline{\cS^+}=\varnothing$.
\end{proof}

In view of Theorem \ref{thm:no-interior}, it is natural to ask under which geometric conditions on $\Om$ and $f$ the degeneracy set $G$ has empty interior. We thus provide two sufficient conditions.

\begin{prop}\label{prop:empty-interior-G}
Let $\Om \subset \RR^N$, $N \ge 2$, be a bounded domain with boundary $\pa\Om$ of class $C^2$ and let $f \in C(\pa\Om)$ be sign-changing. Suppose that either
\begin{enumerate}
\item[(a)] $\Om$ is convex and $\overline{\cS^+} \cap \overline{\cS^-} \subset \operatorname{int}_{\partial\Om}(\overline{\cS})$, or
\item[(b)] $\cS = \{x \in \partial\Om : f(x) \neq 0\}$ is dense in $\partial\Om$.
\end{enumerate}
Then, the degeneracy set $G = \{x \in \Om : d_{\cS^+}(x) = d_{\cS^-}(x)\}$ has empty interior.
\end{prop}

\begin{figure}[htbp]
\centering
\begin{tikzpicture}[scale=1.0]

\begin{scope}[shift={(-3,0)}]
  \fill[gray!10] (0,0) ellipse (2.15 and 1.55);
  \draw[thick, gray!70!black] (0,0) ellipse (2.15 and 1.55);

  \draw[very thick, blue!75!black] (75:2.15 and 1.55) arc (75:165:2.15 and 1.55);
  \draw[very thick, red!75!black] (15:2.15 and 1.55) arc (15:75:2.15 and 1.55);

  \coordinate (Y0) at (0.556,1.497);
  \coordinate (X0) at (0.395,0.662);
  \draw[thick, black] (X0) circle (0.85);
  \draw[thin, black] (X0) -- node[right=1pt] {\scriptsize $r_1$} (Y0);

  \coordinate (Y1) at (-2.077,0.401);
  \coordinate (X1) at (-1.45,-0.35);
  \draw[thick, dashed, blue!75!black] (X1) circle (0.978);
  \draw[thin, dashed, blue!75!black] (X1) -- node[below left=-1pt] {\scriptsize $r_2$} (Y1);

  \fill[black] (Y0) circle (1.5pt) node[above right=0pt, inner sep=1.5pt] {\footnotesize $y_1$};
  \fill[black] (X0) circle (1.5pt) node[below=1.5pt] {\footnotesize $x_1$};
  \fill[blue!75!black] (Y1) circle (1.5pt) node[left=1.5pt] {\footnotesize $y_2$};
  \fill[blue!75!black] (X1) circle (1.5pt) node[below right=0pt, inner sep=1.5pt] {\footnotesize $x_2$};

  \node[blue!75!black] at (-1.15,1.62) {\small $\cS^+$};
  \node[red!75!black] at (1.72,1.35) {\small $\cS^-$};
  \node[gray!75!black] at (0.95,-1.76) {\footnotesize $\partial\Om \setminus \ol{\cS}$};
  \node at (1.15,-0.55) {$\Om$};

  \node at (0,-2.35) {\small (a) $\Om$ convex};  
\end{scope}

\begin{scope}[shift={(3,0)}]
  \fill[gray!10, domain=-2.25:2.25, samples=100]
    plot (\x, {1.55 - 0.18*\x*\x}) -- (2.25,-1.55) -- (-2.25,-1.55) -- cycle;

  \draw[dashed, gray!80!black] (0,1.55) circle (0.95);
  \node[gray!80!black] at (0.92,2.12) {\footnotesize $U_y$};

  \draw[very thick, blue!75!black, domain=-2.25:0, samples=60]
    plot (\x, {1.55 - 0.18*\x*\x});
  \draw[very thick, red!75!black, domain=0:2.25, samples=60]
    plot (\x, {1.55 - 0.18*\x*\x});

  \node[blue!75!black] at (-1.85,1.25) {\small $\cS^+$};
  \node[red!75!black] at (1.85,1.25) {\small $\cS^-$};

  \coordinate (Y) at (0,1.55);
  \coordinate (X) at (0,0.05);
  \coordinate (YN) at (-0.50,1.505);
  \coordinate (XN) at (-0.23,0.032);

  \draw[thick, gray!85!black, fill=gray!20, fill opacity=0.45] (X) circle (0.50);
  \node[gray!85!black] at ([shift={(-90:0.50)}]X) [below=1pt] {\scriptsize $B_s(x)$};

  \draw[thick, black] (X) circle (1.50);
  \node[black] at ([shift={(-50:1.50)}]X) [below right=-1pt] {\scriptsize $B_r(x)$};

  \draw[thick, dashed, blue!75!black] (XN) circle (1.50);
  \node[blue!75!black] at ([shift={(-135:1.50)}]XN) [below left=-1pt] {\scriptsize $B_r(x_n)$};

  \draw[thin, black] (X) -- node[right=1pt] {\scriptsize $r$} (Y);
  \draw[thin, dashed, blue!75!black] (XN) -- (YN);

  \fill[black] (Y) circle (1.5pt) node[above right=0pt, inner sep=1.5pt] {\footnotesize $y$};
  \fill[blue!75!black] (YN) circle (1.5pt) node[above left=0pt, inner sep=1.5pt] {\footnotesize $y_n$};
  \fill[black] (X) circle (1.5pt) node[right=1.5pt] {\footnotesize $x$};
  \fill[blue!75!black] (XN) circle (1.5pt) node[left=1.5pt] {\footnotesize $x_n$};

  \node at (0,-2.35) {\small (b) Local perturbation at $y \in \operatorname{int}_{\partial\Om}(\ol{\cS})$};
\end{scope}
\end{tikzpicture}
\caption{\small Geometric setup in Proposition~\ref{prop:empty-interior-G}. 
(a) 
Since $d_\cS(x_2)\not=d_{\pa\Om}(x_2)$, the ball of radius $r_2$ centered at $x_2$ touches $\ol{\cS}$ at most on one side, hence $y_2\not\in\ol{\cS^+} \cap \ol{\cS^-}$ (here $y_2 \in \ol{\cS^+} \setminus \ol{\cS^-}$). In particular $x_2\not\in G$. A ball of radius $r_1$ centered at $x_1$ touching $\ol{\cS^+} \cap \ol{\cS^-} \subset \operatorname{int}_{\pa\Om}(\ol{\cS})$ at $y_1$ must lie inside $\Om$, yielding $d_\cS(x_1)=d_{\pa\Om}(x_1)$. (b) Shifting $x$ inside the ball $B_s(x) \subset G$ to $x_n = y_n - r\nu_{\pa\Om}(y_n)$ with $y_n \in \cS^+ \cap U_y$ yields a ball of radius $r$ touching $\pa\Om$ uniquely at $y_n$, so $d_{\cS^+}(x_n) = r < d_{\cS^-}(x_n)$, contradicting $x_n \in G$.}
\label{fig:prop34}
\end{figure}
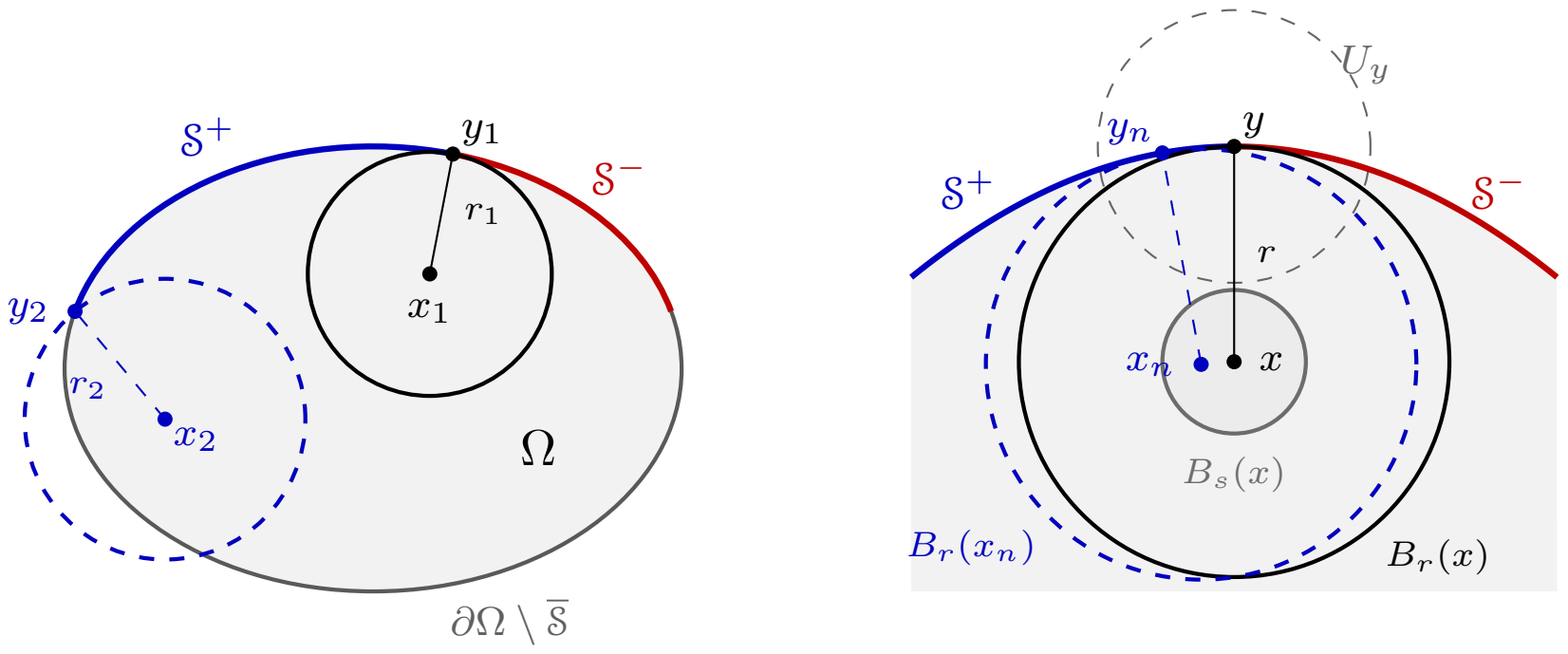

\begin{proof}
Note first that in both cases $d_\cS(x) = \inf_{w \in \cS} |x - w|$ for every $x \in \Om$. In fact, this holds by the convexity of $\Om$, in case (a), and because $d_S = d_{\pa\Om}$ in case (b).
\par
Assume by contradiction that $B_s(x) \subseteq G$ for some $x \in \Om$ and $s > 0$. Let $y \in \overline{\cS}$ be such that $d_\cS(x) = |x - y|$, and set $r = |x - y| > 0$ and $\nu = (y - x)/r$.

Up to replacing $x$ with $x + \ve\nu$ and $s$ with $s - \ve$ for some $0<\ve < \min\{s,r\}$, since $\ol{B_{r-\ve}(x+\ve\nu)} \subset B_r(x) \cup \{y\}$ and $B_r(x) \cap \ol{\cS} = \varnothing$, we may assume that $|x - y| < |x - w|$ for every $w \in \ol{\cS} \setminus \{y\}$. Together with $x \in G$, this gives that $y \in \ol{\cS^+} \cap \ol{\cS^-}$. In both cases (a) and (b), it follows that $y \in \operatorname{int}_{\pa\Om}(\ol{\cS})$, and hence $B_r(x)$ is a locally inner touching ball to $\pa\Om$ at $y$ (see Figure \ref{fig:prop34} (a)). Up to a further replacement of $x$ with $x + \ve\nu$ and $s$ with $s - \ve$, if the largest principal curvature of $\pa\Om$ at $y$ (with respect to the outer unit normal $\nu_{\pa\Om}(y)$) is positive, 
we may also assume that $r < 1/k_{\max}(y)$.
\par
By the continuity of the principal curvatures of $\pa\Om$, there exists an open neighborhood $U_y$ of $y$ in $\RR^N$ such that $U_y \cap \pa\Om \subset \ol{\cS}$ and
\begin{equation}
\label{eq:local-touching}
B_r\big(\zeta - r\nu_{\pa\Om}(\zeta)\big) \cap U_y \subset \Om \ \text{ and } \ \ol{B_r\big(\zeta - r\nu_{\pa\Om}(\zeta)\big)} \cap U_y \cap \pa\Om = \{\zeta\},
\end{equation}
for every $\zeta \in U_y \cap \pa\Om$.
On the other hand, since $\l{\cS} \setminus U_y$ is compact and $y$ is the unique minimizer of $|x - \cdot|$ on $\ol{\cS}$, there exists $\de\in (0, s)$ such that $|x - w| \ge r + 3\de$ for every $w \in \ol{\cS} \setminus U_y$. By the triangle inequality, for every $x' \in B_\de(x)$ and every $w \in \ol{\cS} \setminus U_y$, we have that
\[
|x' - w| \ge |x - w| - |x' - x| > r + 2\delta > |x' - y| \ge d_\cS(x').
\]
Thus, every minimizer in $\ol{\cS}$ of the distance from $x'$ belongs to $U_y \cap \pa\Om$.

Now, choose a sequence of points $y_n$ in $\cS^+$, which converges to $y$, and set $x_n = y_n - r\nu_{\pa\Om}(y_n)$. Since $x_n \to y - r\nu_{\partial\Om}(y) = x$, we have that $x_n \in B_\de(x) \subset B_s(x)$ for any $n$ sufficiently large. By applying \eqref{eq:local-touching} with $\zeta = y_n$, we infer that the unique point in $\ol{\cS}$ minimizing the distance from $x_n$ is $y_n \in \cS^+$. Since $y_n \notin \ol{\cS^-}$ and $\ol{\cS^-}$ is compact, we obtain that $d_{\cS^-}(x_n) > r = d_{\cS^+}(x_n)$, i.e., $x_n \in \Om^+$. This contradicts that $x_n \in B_s(x) \subset G$. (See also Figure~\ref{fig:prop34} (b)).
\end{proof}

As a by-product of our arguments, we conclude this section by giving a refinement of some results obtained in \cite{BMM} for the case $f\ge0$. 

\begin{lem}
\label{lem: suppdense}
    Let $\Om \subset \mathbb R^N$, $N\ge 2$, be a bounded domain with boundary of class $C^{1,1}$. Let $f \in C(\partial \Om)$ be non-negative and let $u$ be the solution of \eqref{heat}, \eqref{cauchy-dirichlet-cond}.
\par
Suppose $D$ is a domain such that $\ol{D}\subset\Om$ and assume that either $\Ga=\pa D$ is differentiable or $D$ satisfies the interior sphere condition. 
\par
If there exists a function  $c:(0,b)\to (0,\infty)$ such that \eqref{stationary} holds with $a=0$,
then $\ol{\cS}=\pa\Om$.  
\end{lem}

\begin{proof}
Lemma \ref{l:pre} gives that $d_\cS\equiv R$ on $\Ga$, where
$$
R=\lim_{t\to 0^+} \left[-4t\log c(t)\right]^{1/2}.
$$
Lemma \ref{lem: constant distance from the boundary} then gives that $d_{\pa\Om}\equiv R$ on $\Ga$.
\par
By defining as before $D_R=\{x\in\RR^N\,:\,|x-y|<R,\,\text{for some $y\in D$}\}$,  we can repeat the same argument of the proof of Theorem \ref{thm:no-interior} (where we showed that $\cS^-=\varnothing$) to deduce that $\pa\Om\setminus\overline\cS=\varnothing$.
\end{proof}

Compared to \cite[Theorem 1.5]{BMM}, in Theorem \ref{t: 2inv} below, we need not assume that $\cS=\cS^+$ is dense in $\pa\Om$. However, the regularity assumptions on the invariant surfaces are slightly more restrictive.
The proof follows immediately by combining Lemma \ref{lem: suppdense} with \cite[Theorem 1.5]{BMM}.

\begin{thm}[Two invariant surfaces for non-negative $f$]\label{t: 2inv}
Let $\Om$, $f$, and $u$ be as in Lemma \ref{lem: suppdense}.
Let $D_1, D_2$ be two domains, with disjoint boundaries $\Ga_1$, $\Ga_2$, satisfying the assumption on $D$ of Lemma \ref{lem: suppdense}. 
\par
Suppose further that \eqref{stationary} holds with $a=0$ on $\Gamma_1$ and $\Gamma_2$, for two positive functions $c_1, c_2:(0,b)\to (0,\infty)$.
Then, $f$ is constant, and hence $D_1$, $D_2$, and $\Om$ are concentric balls.
\end{thm}

\begin{proof}
    It suffices to note that all the assumptions of \cite[Theorem 1.5]{BMM} are satisfied, since, by virtue of Lemma \ref{lem: suppdense}, $\overline{\mathcal S}=\partial\Om$.
\end{proof}

\section{The case in which $\Ga$ touches the boundary}
\label{sec:touches-the-boundary}

In this section, we prove the highlights of this paper, Theorems \ref{thm:locally flat} and \ref{thm:plane-symmetry}, which 
concern the symmetry properties of solutions of \eqref{heat}, \eqref{cauchy-dirichlet-cond} admitting an invariant surface that touches the boundary of $\Om$. 
\par
We start by showing that, under the current assumption, the only possibility for $c$ in \eqref{stationary} is that $c\equiv 0$ on $(0,b)$.

\begin{lem}\label{lem: c=0}
Let $\Om\subset \RR^N$ be a domain and let $f\in C(\pa\Om)$. Assume that  $\Ga\subset\Om$ is such that $\ol{\Ga}\cap\pa\Om$ contains at least one regular point for the Dirichlet problem.
\par
Let $u=u(x,t)$ be the solution of \eqref{heat}, \eqref{cauchy-dirichlet-cond}.  If \eqref{stationary} is satisfied with $a=0$ by a function $c:(0,b)\to \RR$, then $c\equiv 0$ on $(0,b)$.
\end{lem}

\begin{proof}
Let $\overline x\in\pa\Om\cap\overline\Ga$ be a regular point for the Dirichlet problem. 
For every fixed $t>0$, we have that $u(x,t)\to f(\ol{x})$ as $\Om\ni x\to\ol{x}$. Since $\ol{x}\in\ol{\Ga}$ and \eqref{stationary} holds with $a=0$, it follows that $c(t)=f(\ol{x})$ for every $t\in(0,b)$.
Now, fixing any $x\in\Ga$, since $u(x,t)\to 0$ as $t\to 0^+$, we obtain:
\[
f(\ol{x}) = \lim_{t\to 0^+} c(t) = \lim_{t\to 0^+} u(x,t) = 0.
\]
Hence, $c\equiv 0$ on $(0,b)$.
\end{proof}


We now establish an 
odd symmetry property for solutions of the heat equation that vanish on a flat portion of a hyperplane. In what follows, $H$ denotes the hyperplane $\{(x',x_N)\in\RR^N\,:\,x_N=0\}$ and $\cR x$ the mirror reflection in $H$ of a point $x\in\RR^N$.

\begin{lem}\label{prop: odd u}
Let $\Om \subset \RR^N$, $N\ge 2$, be a domain and let $u=u(x,t)$ be a solution of \eqref{heat}.

Assume that there exists $\de>0$ such that $B_\de(0)\subset\Om$ and $u(x,t)=0$ for every $x\in B_\de(0)\cap H$ and every $t\in(a,b)$.
Then $u(x,t)=-u(\cR x,t)$ for every $x\in B_\de(0)$ and every $t\in(a,b)$.
\end{lem}

\begin{proof}
We denote $x=(x', x_N)$, with $x\in\RR^{N-1}$, and use the standard notation $D^k_{x'} u$ for the partial derivatives of $u$ in the variables $x'$. Here, $k\in\NN_0^{N-1}$, with $\NN_0=\NN\cup\{0\}$, is a multiindex and $|k|=k_1+\cdots+k_{N-1}$ denotes its length. Set $B_\de=B_\de(0)$ and $B'_\de=B_\de\cap H$.
\par
Since $u=0$ on $B'_\de$, we easily infer that 
\begin{equation}
\label{e: H-derivatives}
D^k_{x'} u(x,t)=0, \ (k\in\NN_0^{N-1}) \  \mbox{ and } \ \pa_t^nu(x,t)=0, \ (n\in\NN_0),
\end{equation}
for any $x\in B'_\de$, $t\in(a,b)$. 
By combining this information with the fact that $u$ is a solution to the heat equation, we get that
 \[
   \pa^2_{x_N}u(x,t)=\De_{x'}u(x,t)+\pa^2_{x_N}u(x,t)=\De u(x,t)=u_t(x,t)=0,
    \]
for any $x\in B'_\de$ and $t\in(a,b)$.
\par
Next, since $\pa^2_{x_N}u=0$ on $B'_\de\times(a,b)$, we infer that
    \begin{equation}
\label{e: H-derivatives u_NN}
    D^k_{x'} \pa^2_{x_N}u(x,t)=0,
    \end{equation}
for any $t\in(a,b)$ and $k\in\NN_0^{N-1}$.
\par
 Thus, \eqref{e: H-derivatives} and \eqref{e: H-derivatives u_NN} give that
    \begin{multline*}
    \pa^4_{x_N}u(x,t)=\De^2 u(x,t)-\De_{x'}^2 u(x,t)-2\,\De_{x'} \pa^2_{x_N}u(x,t)= \\
    =\De^2 u(x,t)=u_{tt}(x,t)=0,
    \end{multline*}
for any $x\in B'_\de$ and $t\in(a,b)$. Also,
by induction, one similarly proves that all the even-order derivatives in $x_N$ are zero.
    \par
    Since $u(\cdot,t)$ is real-analytic in $x$ for every $t\in(a,b)$, we can expand $u(x',x_N,t)$ and $u(x',-x_N,t)$ in a Taylor series in the variable $x_N$ around $x_N=0$.
 A direct inspection of these expansions gives that $u(x,t)=-u(\cR x,t)$, as desired.
\end{proof}

\begin{cor}\label{cor: odd u}
    Let all the assumptions of Lemma \ref{prop: odd u} hold. Denote by $\Om^*$ the connected component of $\Om\cap \cR(\Om)$ containing the origin. 
    \par
    Then $u(x,t)=-u(\cR x,t)$, for every $x\in\Om^*$ and every $t\in(a,b)$.
    In particular, if $u$ is continuous up to $\pa\Om$, then the conclusion holds for every $x\in\overline{\Om^*}$.
\end{cor}
\begin{proof}
    Let  $v:\Om^*\times(a,b)\to \RR$ be defined by $v(x,t)=u(x,t)+u(\cR x,t)$. Note that $v$ satisfies $\De v=v_t$ in $\Om^*\times(a,b)$.
    Proposition \ref{prop: odd u} entails that $v(x,t)=0$, for every $x\in B_\de(0)$ and every $t\in(a,b)$. The parabolic unique continuation principle yields that $v(x,t)=0$ on the whole domain $\Om^*\times (a,b)$  (see \cite{Ve}).
\end{proof}

With these premises, we are ready to prove our first mirror symmetry result.

\begin{figure}[htbp]
\centering
\begin{tikzpicture}[scale=1.1, >=Stealth]

  \def\DomainOmega{
    (-2.5,0) .. controls (-2.5,1.6) and (-0.7,2.0) .. (0.7,1.6)
             .. controls (1.9,1.25) and (2.7,0.5) .. (2.6,-0.15)
             .. controls (2.5,-0.8) and (1.7,-1.05) .. (1.2,-0.55)
             .. controls (0.85,-0.2) and (0.95,0.45) .. (0.35,0.45)
             .. controls (-0.25,0.45) and (-0.25,-0.85) .. (-1.25,-0.85)
             .. controls (-2.0,-0.85) and (-2.5,-0.5) .. (-2.5,0) -- cycle
  }

  \fill[gray!14] \DomainOmega;

  \begin{scope}
    \clip \DomainOmega;
    \fill[blue!18, yscale=-1] \DomainOmega;
    \draw[thick, dashed, blue!75!black, yscale=-1] \DomainOmega;
  \end{scope}

  \draw[thick, black] \DomainOmega;

  \draw[dashed, gray!80!black] (-3.1,0) -- (3.3,0) node[right, black] {$H$};

  \fill[black] (-1.35,0) circle (1.8pt) node[below=2pt] {$0$};

  \coordinate (X) at (-0.85,0.74);
  \coordinate (RX) at (-0.85,-0.74);

  \draw[thick, red!75!black, fill=red!18, fill opacity=0.5] (X) circle (0.28);
  \draw[thick, teal!75!black, fill=teal!18, fill opacity=0.5] (RX) circle (0.28);

  \fill[red!75!black] (X) circle (1.5pt) node[above right=0pt, inner sep=1pt] {\footnotesize $x$};
  \fill[teal!75!black] (RX) circle (1.5pt) node[below right=1pt] {\footnotesize $\mathcal{R}(x)$};

  \node at (0.35,1.15) {$\Om$};
  \node[blue!65!black] at (-1.35,0.34) {\footnotesize $\Om^*$};

  \begin{scope}[shift={(1.75,1.75)}]
    \fill[gray!14, draw=black] (0,0) rectangle (0.32,0.22);
    \node[right] at (0.38,0.11) {\scriptsize $\Om$};
    \fill[blue!18, draw=blue!75!black] (0,-0.35) rectangle (0.32,-0.13);
    \node[right] at (0.38,-0.24) {\scriptsize $\Om \cap \mathcal{R}(\Om)$};
  \end{scope}

\end{tikzpicture}
\caption{\small The geometric construction of Step~(ii) of the proof of Theorem \ref{thm:locally flat}: 
$\Om^*$ denotes the connected component of $\cR(\pa\Om) \cap \Om$ containing $0$. A point $x \in \pa\Om^* \cap \Om$ lies on $\cR(\pa\Om) \cap \Om$, 
so its reflection $\mathcal{R}(x)$ belongs to $\pa\Om$. The small balls $B_\de(x)$ and $B_\de(\cR(x))$ are also shown.}
\label{fig:thm12-geometry}
\end{figure}
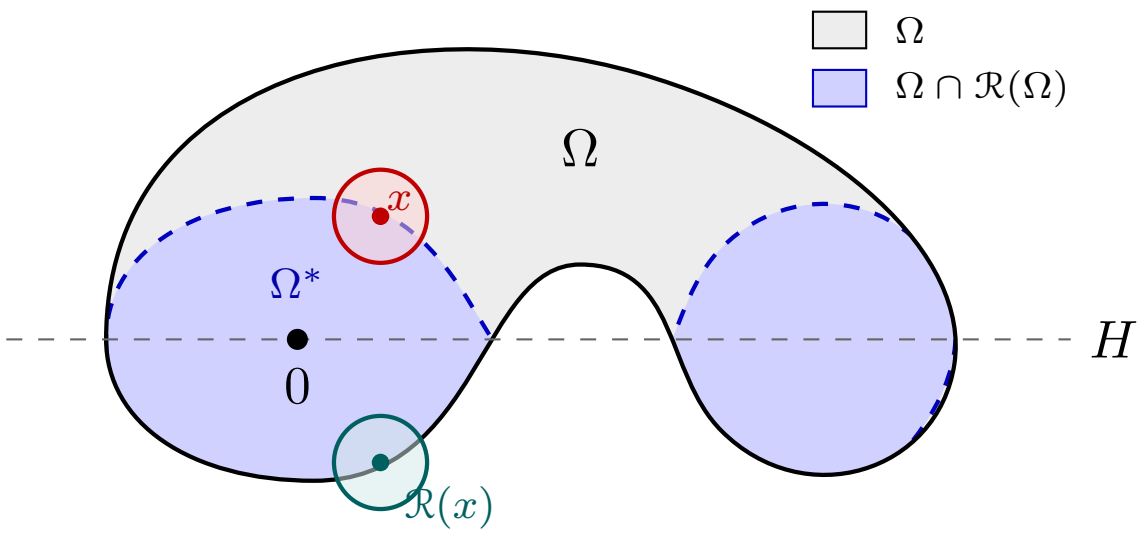

\begin{proof}[Proof of Theorem \ref{thm:locally flat}]
Up to rotations, we can assume $H=\{ x\in\RR^N: x_N=0\}$ and denote by $\cR$ the mirror reflection in $H$. Let $\Om^*$ be the connected component of $\Om\cap \cR(\Om)$ containing the origin. Notice that $\Om^*$ is non-empty, being as $0\in \Om^*$, and open.
\par
We want to prove that $\Om^*=\Om$. The proof is based on the preliminary geometrical claim that \textit{either $\Om^*=\Om$ or  there exists a relatively open subset $A\subset \pa\Om$ such that $\cR(A)\subset \Om \cap \ol{\Om^*}$.} We postpone the proof of  this claim to item (ii) below.
\par
(i) Due to the claim, if  $\Om^* \subsetneq \Om$, then we have the existence of the relevant subset $A$. Since $\cS$ is dense in $\pa\Om$, there exists a point $y\in A\subset\pa\Om$ such that $f(y)\neq 0$; by the claim, the reflected point $y'=\cR y$ belongs to $\Om\cap\ol{\Om^*}$.
\par
Notice that $u\in C(\ol{\Om}\times(0,\infty))$ because $f\in C(\pa\Om)$ and $\pa\Om$ is of class $C^{1,1}$. Thus, Corollary \ref{cor: odd u} applies at the point $y\in\ol{\Om^*}$ for every $t\in(0,b)$, yielding:
\[
f(y) = u(y,t) = -u(y',t) \quad \text{for every } t\in(0,b).
\]
Since $y' \in \Om$, \eqref{heat}--\eqref{cauchy-dirichlet-cond} give that $u(y',t)\to 0$ as $t \to 0^+$, which contradicts that $f(y)\ne 0$.
\par
Thus, we must have that $\Om^*=\Om$. Since we know that $\Om^* \subset \Om \cap \cR(\Om)$, we obtain that $\Om \subset \cR(\Om)$, which, by applying $\cR$ again, yields $\cR(\Om)\subset\Om$, and hence
$\Om^*=\Om=\cR(\Om)$. Corollary \ref{cor: odd u} then gives $u(x,t)=-u(\cR x,t)$ for every $x\in\overline{\Om}$ and every $t\in(0,b)$.  In particular, $f(x)=-f(\cR x)$ for every $x\in\pa\Om$.



 (ii)   {We now prove the geometric claim.}
Assume that $\Om^*\subsetneq\Om$. Since $\Om$ is connected and  $\Om^*$ is non-empty, 
we must have that $\pa\Om^* \cap \Om \neq \varnothing$. Pick a point $x \in \partial\Om^*\cap\Om$. Since $\pa\Om^* \subset \pa(\Om \cap \cR(\Om)) \subset \pa\Om \cup \cR(\pa\Om)$ and $x\in\Om$, we immediately infer that $x\in \cR(\pa\Om)$, i.e. $\cR x \in \pa\Om$ (See Figure~\ref{fig:thm12-geometry} for an illustration of this geometric configuration.)
.
\par
Next, since $\pa\Om$ is of class $C^{1,1}$, we can choose a sufficiently small $\de>0$ so that $\ol{B_\de(x)}\subset \Om$, the set
$E = \Om\cap B_\de(\cR x)$
is connected, and the relatively open subset $A = \pa\Om\cap B_\de(\cR x)$ of $\pa\Om$ is contained in $\ol{E}$. Also, note that $\Om^*\cap B_\de(x)\neq \varnothing$, since $x\in\pa\Om^*$.
\par
Now, to conclude the proof of the claim,
 it suffices to show that $\cR(E)\subset \Om \cap \Om^*$. Indeed, if this holds, then
\[
\cR(A) \subset \cR(\ol{E}) = \ol{\cR(E)} \subset \ol{\Om \cap \Om^*} \subset \ol{\Om^*},
\]
while $\cR(A) \subset \cR(B_\de(\cR x)) = B_\de(x) \subset \Om$. All in all,  we get that $\cR(A) \subset \Om \cap \ol{\Om^*}$, as desired.
\par
We first have that $\cR(E)\subset \Om$. In fact,
the choice of $\de$ and the fact that $E$ is contained in $B_\de(\cR x)=\cR(B_\de(x))$ give that $\cR(E)\subset B_\de(x)\subset \Om$.
\par
We also have that $\cR(E)\subset \Om^*$. In fact, since both $E\subset \Om$ and $\cR(E)\subset \Om$, then $\cR(E)\subset \Om\cap \cR(\Om)$. Moreover,  since $\cR(\Om^*\cap B_\de(x))\subset E$ or, which is the same, $\Om^*\cap B_\de(x)\subset \cR(E)$, we get that $\Om^*\cap \cR(E) \neq \varnothing$,  being as $\Om^*\cap B_\de(x)\neq \varnothing$. Since $\cR(E)$ is connected ($E$ is connected), then $\cR(E)$ cannot intersect a connected component of $\Om\cap \cR(\Om)$ different from $\Om^*$. Hence, $\mathcal R(E)\subset \Om^*$.
\par
All in all, combining the two inclusions gives $\cR(E)\subset \Om\cap \Om^*$, which proves the claim and concludes the proof.
\end{proof}

\begin{rem}
 {\rm    It is interesting to note that the local information $u=0$ on $H\cap B_\de$ propagates beyond the connected component of $\Om\cap H$ containing $B_\de$. Indeed, the conclusion of Theorem \ref{thm:locally flat} extends the validity of $u=0$ to the entire set $\ol{\Om} \cap H$.
}
\end{rem}

We now have all the ingredients to prove our second mirror symmetry result. 

\begin{proof}[Proof of Theorem \ref{thm:plane-symmetry}]
(i) Let $\ol{x}\in\pa\Om$ be an endpoint of $\Ga$. 
Since $\Om$ is of class $C^{1,1}$, Lemma \ref{lem: c=0} applies, and hence
       \begin{equation}
           \label{e:U_zero}
           u(x,t)=0 \ \mbox{ for every } \ x \in \Gamma, \ t\in(0,b).
       \end{equation}
This information and the formula \eqref{e:varadhan_BMM} entail that an $x\in\Ga$  belongs neither to $\Om^+$ nor to $\Om^-$. Thus, $x\in G$, which gives that $\Ga\subset G$.
\par
We now prove that $\Ga$ must contain a segment. For $\de>0$, set \[
\Om_\de=\{x\in\Om\,: d_{\pa\Om}(x)<\de\}.
\]
Since $\pa\Om$ is of class $C^{1,1}$, then it has positive reach. Namely, there exists $\de>0$ and a continuous function $\Pi:\Om_\de\to\pa\Om$,
associating each $x$ to the unique point $\Pi(x)\in\pa\Om$ such that 
\[
d_{\pa\Om}(x)=|x-\Pi(x)|.
\]
       Moreover, for every $y\in\pa\Om$, $\Pi^{-1}(y)=\{y-t\nu\,:\,t\in(0,\delta)\}$, where $\nu$ is the outer unit normal to $\pa\Om$ at $y$.
       \par
       As already observed, $\Ga\subset G$. Thus, $\Pi(\Ga\cap\Om_\de)\subset f^{-1}(\{ 0\})$. Since $\Pi$ is continuous and, by our assumptions on $f$, $f^{-1}(\{ 0\})$ is nowhere dense in $\pa\Om$, then $\Pi$ must be locally constant on $\Ga\cap\Om_\de$. Namely, $\Ga\cap \Om_\de$ coincides with a segment of the form $\{y-t\nu\,:\,t\in(0,\de)\}$, for some $y\in\pa\Om$, at least in a neighborhood of $y$. This concludes the proof of (i).
\par
(ii), (iii), and (iv)
Let $\ell$ be the line containing that segment. Without loss of generality we can assume that $0\in\ell$ and invoke Theorem \ref{thm:locally flat}.
\par
(v) Since $\Om$ is simply connected, there exists a (indeed conformal) homeomorphism
$h$ from $\Om$ to the unit disk  $B$. Moreover, since $\pa\Om$ is of class $C^{1,1}$, $h$ extends to a homeomorphism (still denoted by $h$) from $\ol{\Om}\to \ol{B}$. 
\par
Denote by $H_1$ and $H_2$ the two open half-planes such that $\RR^2\setminus \ell= H_1 \cup H_2$ and set $\Om_i = \Om \cap H_i$ ($i=1,2$). We claim that $\Om_1$ (and symmetrically $\Om_2$) is connected, so that $\Om\setminus \ell = \Om_1 \cup \Om_2$ has exactly two connected components. Indeed, if $A$ were a connected component of $\Om_1$, then the symmetric set $\widetilde{A} = A \cup \cR(A) \cup (\overline{A}\cap\Om\cap\ell)$ would be both open and closed in $\Om$ (as $\pa A \cap \Om \subset \Om\cap\ell$). Since $\Om$ is connected, we must have $\widetilde{A}=\Om$, which proves that $\Om_1$ is connected.
\par
On the other hand, since $h$ maps the connected components of $\Om\cap\ell$ onto pairwise disjoint simple curves in $B$ with endpoints on $\pa B$, the number of connected components of $B\setminus h(\Om\cap\ell)$ equals the number of connected components of $\Om\cap \ell$  plus $1$ . Since $B\setminus h(\Om\cap\ell) = h(\Om\setminus \ell)$ has exactly two connected components, we conclude that $\Om\cap\ell$ has a single connected component, i.e., $\Om\cap\ell$ is connected.
\end{proof}

Given $x\in \pa\Om$, we define the line $\ell_x$ as
\[
\ell_x=\left\{x+s\nu_{\pa\Om}(x):\,s\in\RR\right\}.
\]

\begin{cor}
\label{cor: Om periodic 1}
    Let $\Om$, $f$, $u$ and $\Ga$ be as in Theorem \ref{thm:plane-symmetry}. Let $p, q\in\pa\Om$ be the endpoints of $\Ga$ and assume $\ell_p\not=\ell_q$.
Then, we have that
    \begin{enumerate}[(a)]
        \item $\ell_p$ and $\ell_q$ are not parallel;
        \item if we denote $z=\ell_p\cap\ell_q$ and $\te$ the (acute) angle between $\ell_p$ and $\ell_q$, then $\cP(\Om)=\Om$, where $\cP$ is the rotation by the angle $2\theta$ centered at $z$;
        \item both $f$ and $u$ are $\cP$-periodic, namely, $f(y)=f(\cP(y))$ for any $y\in\pa\Om$ and $u(x,t)=u(\cP(x),t)$, for any $x\in\Om$ and $t>0$;
        \item $\theta$ is a rational multiple of $\pi$;
        \item if $\Om$ is simply connected, then $z\in\Om$. 
    \end{enumerate}
\end{cor}

\begin{proof}
By arguing as in the proof of Theorem \ref{thm:plane-symmetry}, we have that both $\ell_p$ and $\ell_q$ coincide with $\Ga$ in a neighborhood of $p$ and $q$. Then the conclusions of Theorem \ref{thm:plane-symmetry} hold for both $\ell_p$ and $\ell_q$.
\par
We denote by $\cR_p$ and $\cR_q$ the reflection with respect to $\ell_p$ and $\ell_q$.
    \par
(a) Thanks to item (iii) of Theorem \ref{thm:plane-symmetry}, we have that $\Om=\cR_p(\cR_q(\Om))$.
    If $\ell_p$ and $\ell_q$ were disjoint, then $\cR_p(\cR_q(\Om))$ would be a translate of $\Om$. Thus,  $\Om=\cR_p(\cR_q(\Om))$ would not be possible, since $\Om$ is bounded.
\par
 (b), (c) These items follow by applying twice Theorem \ref{thm:plane-symmetry} using $\ell_p$ and $\ell_q$ as axes of symmetry and by observing that $\cP=\cR_p\circ \cR_q$.
\par
(d) Assume by contradiction that $\theta$ is an irrational multiple of $\pi$. Thus, the angles of the form $2k\te$, $k \in \NN$, are dense modulo $2\pi$ in $[0,2\pi]$. Since, for every $k \in \NN$, $\Om=\cP^k(\Om)$, $\pa\Om$ is the union of circumferences centered at $z$. Here, $\cP^k$ denotes the $k$-times composition of $\cP$ with itself.
    In particular, since $f(p)=0$ and $f$ is $\cP^k$-periodic and continuous, we have that $f=0$ on all the circumference $\{y\in\RR^2\,:\,|y-z|=|p-z|\}$, thus violating our assumption on $f$.
    \par
(e) Since $\Om$ is simply connected and $\pa\Om$ is of class $C^{1,1}$, there exists a homeomorphism $h:\ol{\Om}\to \ol{B}$. The rotation $\cP$ can be lifted to a continuous function $g:\ol{B}\to\ol{B}$, as $g=h\circ\cP\circ h^{-1}$. The Brouwer fixed point theorem then states that $g$ has a fixed point $x$, namely $\cP(h^{-1}(x))=h^{-1}(x)$. Hence,  $ h^{-1}(x)$ is a fixed point for $\cP$ and we deduce that $\ol\Om\ni h^{-1}(x) =z$.
    \par
In order to conclude the proof, assume by contradiction $z\in\pa\Om$. Then, since $\Om$ is invariant under the rotation $\cP$, we have that both $\nu_{\pa\Om}(z)$ and $\cP(\nu_{\pa\Om}(z))$ are outer normals to $\pa \Om$ and this is not possible unless $\cP$ is the identity because $\pa\Om$ is of class $C^{1,1}$ (hence has a unique outer unit normal at $z$).
\end{proof}

\begin{rem}
{\rm
(i)
Notice that in Corollary \ref{cor: Om periodic 1}, whenever $\ell_p \ne \ell_q$, the intersection point $z= \ell_p \cap \ell_q$ necessarily coincides with the center of mass (barycenter) of $\Om$, regardless of whether $\Om$ is simply connected. Indeed, since $\ell_p$ and $\ell_q$ are distinct intersecting lines, the rotation $\cP$ by $2\theta$ around $z$ is non-trivial and admits $z$ as its unique fixed point in $\RR^2$. On the other hand, since $\cP(\Om) = \Om$ by item (b) of Corollary \ref{cor: Om periodic 1}, the center of mass of $\Om$ is a fixed point of $\cP$. Thence, it must coincide with $z$. 
\par
(ii) Notice that, when the invariant surface $\Ga$ has a corner $z\in\Om$, then we must have that  $\na u(z,t)=0$ for any $t>0$, i.e. $z$ is invariant for the gradient of $u$. This situation has been studied in \cite{MS3, MS4}, in the context of stationary hot spots.
}
\end{rem}

\begin{rem}
{\rm
As already noted in the Introduction, we emphasize that Theorem \ref{thm:plane-symmetry} (as well as Corollary \ref{cor: Om periodic 1}) requires no global topological assumptions on the invariant curve $\Ga$. In particular, $\Ga$ need not be a simple curve, nor is it assumed to disconnect $\Om$ (for instance, $\Ga$ may even have self-intersections, or, as we shall see in the example below, be a curve connecting different connected components of the boundary). 

This stands in sharp contrast to the setting of Section~\ref{sec:no-existence} (as well as \cite{MS1, BMM}), where $\Gamma = \partial D$ is assumed to be the boundary of a subdomain compactly contained in $\Om$. Here, instead, the local geometric structure of the degeneracy set $G$ near $\partial\Om$ suffices to force $\Gamma$ to contain a flat segment, from which global plane symmetry follows by analytic continuation.
}
\end{rem}

The following example shows that the assumption that $\Om$ is simply connected of item (v)  of Theorem \ref{thm:plane-symmetry} and item (e) of Corollary \ref{cor: Om periodic 1} cannot be dropped.

\begin{ex}\label{ex:annulus}
{\rm
Let $\Om$ be the annulus $\Om = B_2(0) \setminus \overline{B_1(0)} \subset \RR^2$
and prescribe on $\pa\Om$ the boundary data $f(x_1, x_2) = x_1 x_2$. Note that both $\Om$ and $f$ are odd with respect to reflections in the coordinate axes.
\par
By uniqueness for \eqref{heat}, \eqref{cauchy-dirichlet-cond}, the solution $u$ satisfies
\[
u(x_1, -x_2, t) = -u(x_1, x_2, t) \quad \text{and} \quad u(-x_1, x_2, t) = -u(x_1, x_2, t)
\]
for every $(x_1, x_2) \in \Om$ and $t > 0$. In particular, $u(x,t) = 0$ on the portions of coordinate axes contained in $\Om$ for all $t > 0$.
It is clear that the horizontal  portion is disconnected, showing that item (v) of Theorem \ref{thm:plane-symmetry} fails. Moreover, the origin (i.e. the intersection of the two axes)  lies outside $\Om$, showing that item (e) of Corollary \ref{cor: Om periodic 1} fails, as well.(See Figure \ref{fig:annuli} (a).)
}
\end{ex}

\begin{cor}
\label{cor: Om periodic 2}
    Let $\Om$, $f$, $u$, and $\Ga$ be as in Theorem \ref{thm:plane-symmetry} and assume that $\Om$ is simply connected.  Denote by $p$ and $q$ the endpoints of $\Ga$. 
\par
Assume that $\Ga$ is not fully contained in one of the lines $\ell_p$ or $\ell_q$.
    Then, we have that
    \begin{enumerate}[(i)]
    \item $\ell_p\not=\ell_q$;
    in particular, all the conclusions of Corollary \ref{cor: Om periodic 1} hold;
    \item $\Ga$ is the union of the two line segments $[p\, z]$ and $[z\, q]$, where $z=\ell_p\cap\ell_q$.
    \end{enumerate}
\end{cor}
\begin{proof}
    Let $\ga:[0,|\Ga|]\to \ol{\Om}$ be a parametrization of $\Ga$; in particular, we have that $\ga(0)=p$ and $\ga(|\Ga|)=q$. 
    \par
(i) By contradiction, assume that $\ell_p=\ell_q=\ell$. 
We know from  Theorem \ref{thm:plane-symmetry} that there exist $0<s_1<s_2<|\Ga|$ such that $\ga(s)\subset\ell$, for every $s\in[0,s_1]\cup[s_2,|\Ga|]$. Let $\ga_r$ be the restriction of $\ga$ to the interval $[s_1,s_2]$. Note that $\ga_r([s_1, s_2])$ is fully contained in $\Om$ with endpoints in $\ell$.
    \par
    Let $\cR$ denote the mirror reflection in $\ell$ and let $\ga_\cR(s)=\cR(\ga_r(s))$.
We define a closed curve $\si$ as the union of the supports of $\ga_r$ and $\ga_\cR$.
    Clearly, the support of $\si$ is contained in $\Om$ and symmetric with respect to $\ell$. Since $\Om$ is a simply connected domain, it is easy to show that there exists at least one connected subdomain $D\subset\Om$, with $\pa D\subset \si$, which is symmetric with respect to $\ell$.
    \par
    We can now prove that $u=0$ on $\pa D$. Indeed, arguing as in  the proof of Theorem \ref{thm:plane-symmetry} we know that $u=0$ on $\ga_r$. Also, item (iv) of Theorem \ref{thm:plane-symmetry} ensures that $u=0$ also on $\ga_\cR$, and hence $u=0$ on $\si$. Since $\pa D \subset \si$,  then $u=0$ on $\partial D$.
Hence, $u$ is the solution of the heat equation in $D\times (0,b)$, that equals $0$ at the parabolic boundary. Thus, $u\equiv 0$ in $D\times [0,b)$. This is a contradiction.
    \par
(ii)    Let $z$ and $\cP$ be as in Corollary \ref{cor: Om periodic 1}.
    As before, we can find $\ol{s}$ with $0<s_1<s_2<\ol{s}$ such that $\ga([0,s_1])\subset\ell_p$ and $\ga([s_2,\ol{s}])\subset \ell_q$.
    \par
    Let $\ga_r$ be as above and let $\ol{\ga}$ be a parametrization of the union of the line segments $[\ga(s_1)\,z]$ and $[z\,\ga(s_2)]$. By item (e) of Corollary \ref{cor: Om periodic 1}  and item (v) of Theorem \ref{thm:plane-symmetry} , we deduce that $\ol{\ga}$ lies in $\Om$. Then, the curve $\si$, the junction of $\ga_r$ and $\ol{\ga}$, is a closed loop in $\Om$. Clearly, $u=0$ on $\si$ and $\si$ contains the boundary of some subdomain $D\subset \Om$. The conclusion then follows by arguing as in the proof of item (i).
\end{proof}

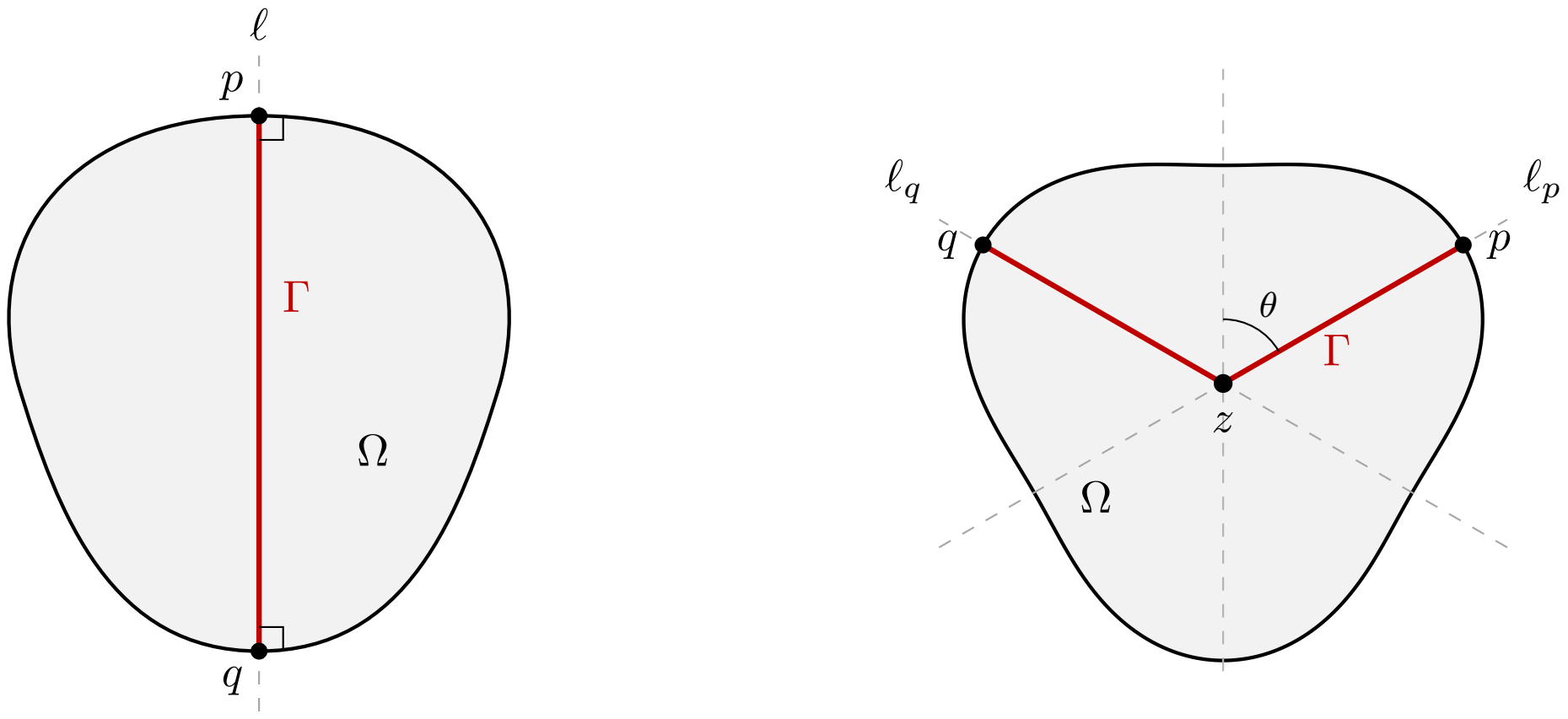
\begin{figure}[htbp]
\centering
\begin{tikzpicture}[scale=1.05, >=Stealth]

\begin{scope}[shift={(-3.6,0)}]
  \draw[thick, fill=gray!10]
    (0,2) .. controls (1.4,2) and (2.1,1.1) .. (1.8,0)
          .. controls (1.5,-1.0) and (1.1,-2) .. (0,-2)
          .. controls (-1.1,-2) and (-1.5,-1.0) .. (-1.8,0)
          .. controls (-2.1,1.1) and (-1.4,2) .. (0,2);

  \draw[dashed, gray!70] (0,-2.45) -- (0,2.45) node[above, black] {$\ell$};
  \draw[very thick, red!75!black] (0,-2) -- (0,2);

  \fill[black] (0,2) circle (1.8pt) node[above left] {$p$};
  \fill[black] (0,-2) circle (1.8pt) node[below left] {$q$};

  \draw[thin] (0,1.82) -- (0.18,1.82) -- (0.18,2);
  \draw[thin] (0,-1.82) -- (0.18,-1.82) -- (0.18,-2);

  \node at (0.85,-0.5) {$\Om$};
  \node[red!75!black] at (0.28,0.65) {$\Gamma$};

  \node at (0,-2.95) {\small (a) Single invariant chord ($\ell_p = \ell_q = \ell$)};
\end{scope}

\begin{scope}[shift={(3.6,0)}]
  \draw[thick, fill=gray!10, domain=0:360, samples=180, smooth, variable=\t]
    plot ({(1.85 + 0.22*sin(3*\t))*cos(\t)}, {(1.85 + 0.22*sin(3*\t))*sin(\t)});

  \draw[dashed, gray!70] ({-2.45*cos(30)},{-2.45*sin(30)}) -- ({2.45*cos(30)},{2.45*sin(30)}) node[above right, black] {$\ell_p$};
  \draw[dashed, gray!70] ({-2.45*cos(150)},{-2.45*sin(150)}) -- ({2.45*cos(150)},{2.45*sin(150)}) node[above left, black] {$\ell_q$};
  \draw[dashed, gray!60] (0,-2.15) -- (0,2.35);

  \coordinate (Z) at (0,0);
  \coordinate (P) at ({2.07*cos(30)},{2.07*sin(30)});
  \coordinate (Q) at ({2.07*cos(150)},{2.07*sin(150)});

  \draw[very thick, red!75!black] (P) -- (Z) -- (Q);

  \fill[black] (P) circle (1.8pt) node[right=2pt] {$p$};
  \fill[black] (Q) circle (1.8pt) node[left=2pt] {$q$};
  \fill[black] (Z) circle (2pt) node[below=3pt] {$z$};

  \draw[thin] ({0.48*cos(30)},{0.48*sin(30)}) arc (30:90:0.48);
  \node at ({0.68*cos(60)},{0.68*sin(60)}) {\footnotesize $\theta$};

  \node[red!75!black] at (0.85,0.25) {$\Gamma$};
  \node at (-0.95,-0.85) {$\Om$};
  \node at (0,-2.95) {\small (b) Corner at $z = \ell_p \cap \ell_q$ ($\theta = \pi/3$)};
\end{scope}

\end{tikzpicture}
\caption{(a) When $\Ga$ lies on a single line $\ell$, $\Om \cap \ell$ is a single chord orthogonal to $\pa\Om$ (Theorem \ref{thm:plane-symmetry}). (b) When $\Ga$ is not contained in a single line, $\Ga = [p\,z] \cup [z\,q]$ consists of two segments meeting at the center of mass $z \in \Om$ at an angle  which is a multiple of $\te=\pi/n$ for $n\in\NN$ (Corollary \ref{cor: Om periodic 1}). }
\label{fig:simply-connected}
\end{figure}

The two possible configurations for $\Gamma$ in a simply connected domain described in Theorem \ref{thm:plane-symmetry}, Corollary \ref{cor: Om periodic 1}, and Corollary \ref{cor: Om periodic 2} are illustrated in Figure \ref{fig:simply-connected}.

\begin{rem}
\label{rem: non simply connected}
{\rm
In light of Example \ref{ex:annulus}, if $\Om$ is not simply connected and $z \notin \Om$, a single invariant curve $\Ga \subset \ol{\Om}$ with endpoints $p, q \in \pa\Om$ obviously cannot be the union of the two segments joining $p$ to $z$ and $z$ to $q$. 
\par
An interesting open question is  whether, on a non simply connected domain, one can construct a non-straight invariant curve $\Ga$ (with $\Ga \setminus \{ p, q\} \subset \Om$) that bypasses a hole by connecting two distinct symmetry rays via a nodal arc.
}
\end{rem}

\begin{ex}\label{ex:harmonic-vs-heat}
{\rm
In connection with Corollary \ref{cor: Om periodic 2}, and the open question raised in Remark \ref{rem: non simply connected}, we conclude with an explicit example for a planar annulus. Our purpose is twofold. On the one hand, we want to compare the parabolic problem~\eqref{heat},~\eqref{cauchy-dirichlet-cond} with its stationary (as $t\to\infty$) counterpart:
\[
\De v = 0 \quad \text{in } \Om, \qquad v = f \quad \text{on } \pa\Om.
\]
In fact, we show that a curved invariant arc by-passing the hole of the annulus does exist in the stationary setting. On the other hand, we also show that, in the parabolic case, this natural radial construction fails to produce a time-invariant by-passing curve (see Figure \ref{fig:annuli} (b)). This suggests that a rigidity conclusion in the spirit of Corollary~\ref{cor: Om periodic 2} may still persist even on non-simply connected domains.
\par
Thus, consider the planar annulus $\Om = B_R \setminus \overline{B_1}$, with $R > 1$, centered at the origin. Prescribe the boundary data
\[
f(x_1, x_2) = x_2 \quad \text{on } \pa B_1, \qquad f(x_1, x_2) = -c\,x_2 \quad \text{on } \pa B_R,
\]
for some constant $c > 0$. In polar coordinates $(r,\varphi)$, the harmonic function $v$ is  given by
\[
v(r\cos\fhi, r\sin\fhi) = \left( -\frac{1+cR^2}{R^2-1}\,r + \frac{(1+c)R^2}{R^2-1}\,\frac{1}{r} \right)\sin\fhi.
\]
So, its zero set in $\Om$ consists of two segments 
$$
\{ (x_1, 0): 1\le |x_1|\le R, x_2=0\}
$$ 
and the intermediate circle $\pa B_{r_c}$ of radius
\[
r_c = R\sqrt{\frac{1+c}{1+cR^2}} \in (1,R).
\]
\par
Consequently, for instance, the curve $\Ga$ given by
$$
\bigl\{(x_1,0) : r_0 \le x_1 \le R\bigr\}\cup\bigl\{ (x_1, x_2)\in \pa B_{r_c}:  x_2\ge 0\bigr\}\cup \bigl\{(x_1,0) : -R \le x_1 \le -r_c\bigr\}
$$
is a simple curve with both endpoints on $\pa\Om$ and $v=0$ on $\Ga$.
This means that, on non-simply connected domains, an analogue of Corollary~\ref{cor: Om periodic 2} fails for $v$.
\par
On the other hand, the corresponding solution $u(x,t)$ of problem \eqref{heat}, \eqref{cauchy-dirichlet-cond} can be found by separating variables as
$$
u(r\cos\fhi, r\sin\fhi, t)=U(r,t)\,\sin\fhi,
$$
where $U$ is the solution of the problem:
\begin{eqnarray*}
&&U_t(r,t)=U_{rr}(r,t)+\frac1{r}\,U_r(r,t)-\frac1{r^2} U(r,t), \ 1<r<R, \ t>0,\\
&&U(r,0)=0, \ 1<r<R, \\
&&U(1,t)=1, \quad U(R,t)=-c\,R, \ t>0.
\end{eqnarray*}

\begin{figure}[htbp]
\centering
\begin{tikzpicture}[scale=1.05, >=Stealth]

\begin{scope}[shift={(-3.2,0)}]
  \draw[thick, fill=gray!10, even odd rule] (0,0) circle (2.1) (0,0) circle (0.95);

  \draw[dashed, gray!70] (-2.4,0) -- (2.4,0);
  \draw[dashed, gray!70] (0,-2.4) -- (0,2.4);

  \draw[very thick, red!75!black] (0.95,0) -- (2.1,0);
  \draw[very thick, red!75!black] (-2.1,0) -- (-0.95,0);
  \draw[very thick, red!75!black] (0,0.95) -- (0,2.1);
  \draw[very thick, red!75!black] (0,-2.1) -- (0,-0.95);

  \node[blue!75!black] at (1.15,1.15) {$+$};
  \node[teal!70!black] at (-1.15,1.15) {$-$};
  \node[blue!75!black] at (-1.15,-1.15) {$+$};
  \node[teal!70!black] at (1.15,-1.15) {$-$};

  \node at (0,-2.85) {\small (a) Example \ref{ex:annulus}: $f(x_1,x_2)=x_1 x_2$};
\end{scope}

\begin{scope}[shift={(3.2,0)}]
  \draw[thick, fill=gray!10, even odd rule] (0,0) circle (2.2) (0,0) circle (0.85);

  \draw[very thick, red!75!black] (0.85,0) -- (2.2,0);
  \draw[very thick, red!75!black] (-2.2,0) -- (-0.85,0);

  \draw[dotted, thick, gray!85!black] (0,0) circle (1.525);
  \draw[dashed, thick, blue!75!black] (0,0) circle (1.25);
  \draw[thick, red!75!black] (0,0) circle (1.38);

  \node[blue!75!black] at ({1.25*cos(65)},{1.25*sin(65)}) [below left=-2pt] {\scriptsize $\partial B_{r_c}$};
  \node[red!75!black] at ({1.38*cos(125)},{1.38*sin(125)}) [above left=-2pt] {\scriptsize $\pa B_{r(t)}$};
  \node[gray!85!black] at ({1.525*cos(-45)},{1.525*sin(-45)}) [below right=-2pt] {\scriptsize $G$};

  \node[blue!75!black] at (0,0.48) {\scriptsize $f=x_2$};
  \node[teal!70!black] at (0,2.42) {\scriptsize $f=-c\,x_2$};

  \node at (0,-2.85) {\small (b) Example \ref{ex:harmonic-vs-heat}: moving circle $\partial B_{r(t)}$};
\end{scope}

\end{tikzpicture}
\caption{\small Non-simply connected domains. (a) In Example \ref{ex:annulus}, the intersection of each symmetry line with $\Om$ is disconnected, and the intersection point of the symmetry lines lies in the hole outside $\Om$. (b) In Example \ref{ex:harmonic-vs-heat}, the zero set of $u(\cdot,t)$ consists of two (invariant in time) horizontal segments and a circle $\pa B_{r(t)}$ that moves from the degeneracy set $G = \pa B_{(1+R)/2}$ (dotted) toward the harmonic nodal circle $\pa B_{r_c}$ (dashed), preventing any invariant  by-passing  curve.}
\label{fig:annuli}
\end{figure}
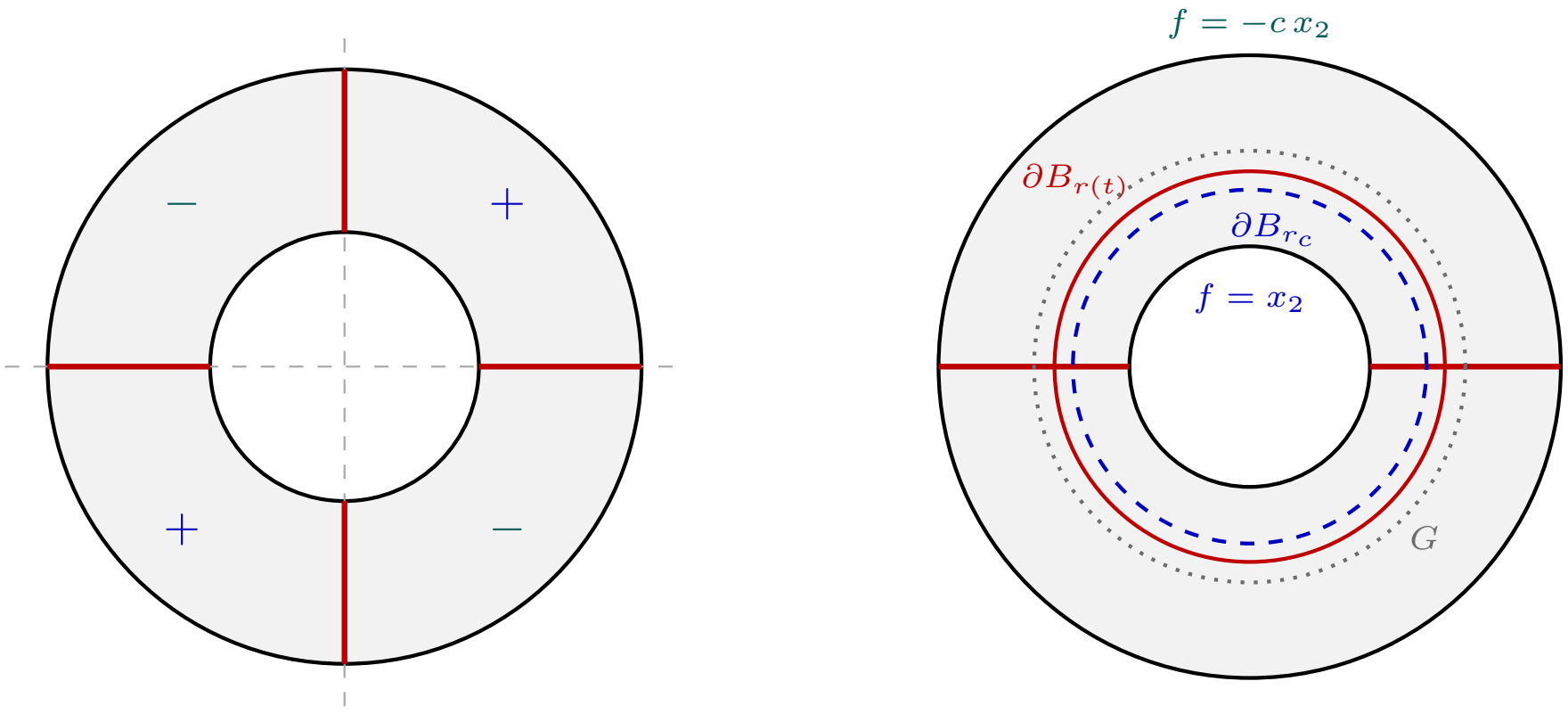

\par
Thus, the zero set of $u$ is made of the two relevant (time-invariant) segments above and a circle $\pa B_{r(t)}$. Notice that, by the maximum principle, $U(\cdot, t)$ admits a unique zero $r(t) \in (1,R)$.

For appropriate choices of $c$, this circle surely moves in time. In fact, $r(t)\to r_c$ as $t\to\infty$. Moreover, it holds that $r(t)\to (1+R)/2$ as $t\to 0^+$, by formula \eqref{e:varadhan_BMM} and the fact that the degeneracy set $G$ lies at equal distance from $\pa B_1$ and $\pa B_R$. Hence, when $c>0$ is such that 
$$
R\sqrt{\frac{1+c}{1+cR^2}}\ne\frac{1+R}{2}, \ \mbox{ that is } \ c\neq \frac{3R+1}{R^2(R+3)},
$$ 
we obtain that the circle $\pa B_{r(t)}$ is not time-invariant.
\par
Actually, $\pa B_{r(t)}$ is never time-invariant, even when $c$ is chosen so that $r_c = (1+R)/2$. Indeed,  we can observe that if $r(t)=r_0$ for some $r_0$, then $U(r_0,t)=0$ for every $t>0$, and hence $V_\ve(r_0)=0$ for every $\ve>0$, where
\[
V_\ve(r)=\frac{1}{\ve^2}\int_0^\infty e^{-t/\ve^2}U(r,t)\,dt
\]
(see also \cite{BMM}). Since $V_\ve$ satisfies 
\begin{eqnarray*}
\label{V}
&V_\ve''+\dfrac{1}{r}V_\ve'
-\left(\dfrac{1}{r^2}+\dfrac{1}{\ve^2}\right)V_\ve=0, \
 1<r<R,  \\ 
&V_\ve(1)=1,\
V_\ve(R)=-cR,
\end{eqnarray*} 
then it can be expressed explicitly as a linear combination of the modified Bessel functions $I_1(r/\ve)$ and $K_1(r/\ve)$. By exploiting their asymptotic behavior as $\ve\to0^+$, one can also rule out the case $
c=\frac{3R+1}{R^2(R+3)}$.
}

\end{ex}

\section*{Acknowledgements}
The authors are supported by  the Gruppo Nazionale per l'Analisi Matematica, la Probabilit\`a e Applicazioni
(GNAMPA) of the Istituto Nazionale di Alta Matematica (INdAM).
D.B. was also supported by MUR - M4C2 1.5 of PNRR with grant no. ECS00000036. M. M. was also supported by MIMIT - project "SMART E-DRIVING - SED'" n. F/340045/04/X59 - CUP: B89J24001370005.
\par
Declaration: the figures were created with the help of Gemini.

\end{document}